\documentclass[12pt]{article}

\usepackage[english]{babel}
\usepackage[utf8]{inputenc}
\usepackage[T1]{fontenc}
\usepackage{algorithmic, algorithm}

\usepackage{graphicx}
\usepackage{caption, subcaption}
\usepackage[title]{appendix}
\usepackage{tikz}
\usepackage{pgfplots}
\usepackage{cutwin}
\graphicspath{ {images/} }
\usetikzlibrary{intersections,decorations.pathreplacing,decorations.markings,calc,angles,quotes,arrows.meta,pgfplots.fillbetween,patterns}

\usepackage[a4paper,top=2.9cm,bottom=3.5cm,left=2.5cm,right=2.5cm,marginparwidth=1.75cm]{geometry}

\usepackage{amsmath,yhmath}
\usepackage{amsthm}
\usepackage{bm}
\usepackage{amssymb}
\usepackage{hyperref}
\usepackage{cleveref}
\usepackage{epstopdf}
\usepackage{comment}
\usepackage{todonotes}
\usepackage{color}
\usepackage{float}

\usepackage[numbers]{natbib}

\newtheorem{thm}{Theorem}[section]
\newtheorem{lem}[thm]{Lemma}

\newtheorem{corollary}[thm]{Corollary}

\theoremstyle{definition}

\newtheorem{rmk}[thm]{Remark}
\numberwithin{equation}{section}

\renewcommand{\L}{\mathcal{L}}

\newcommand{\R}{\mathbb{R}}

\usepackage{soul}
\sethlcolor{cyan}
\usepackage{xcolor}

\makeatletter
\newcommand{\neutralize}[1]{\expandafter\let\csname c@#1\endcsname\count@}
\makeatother

\title{Discrete Convergence Analysis and Local Time-Stepping For Wave Equations with Time-Dependent Coefficients}

\author{
	Oussama Al Jarroudi\thanks{\footnotesize Department of Mathematics and Computer Science, 
		University of Basel, 
		Spiegelgasse 1, CH-4051 Basel, Switzerland (oussama.aljarroudi@unibas.ch, marcus.grote@unibas.ch).} \and Marcus J. Grote\footnotemark[1]}

\date{\today}

\begin{document}
	\maketitle
	
	\begin{abstract}
	Error estimates are proved for fully discrete finite element approximations to the solution of second-order hyperbolic partial differential equations with coefficients varying in both space and time. Optimal rates of convergence in the energy norm are proved for a leapfrog/Crank-Nicolson time-stepping scheme combined with conforming finite elements in space. The analysis relies on the time-dependent Ritz-like projection introduced in \cite{aljarroudi_grote}, together with a weighted norm technique to handle the non-conservative nature of the problem. To overcome the stringent stability restriction imposed by a few small elements in the mesh, a local time-stepping method is proposed which preserves second-order accuracy without sacrificing explicitness. Numerical experiments corroborate the rates of convergence.
\end{abstract}
\vspace{0.5cm}
\noindent{\textbf{MSC codes}: 35J05, 35C20, 35P20
		
\vspace{0.2cm}
\vspace{0.5cm}	

\section{Introduction}

The numerical simulation of wave phenomena plays a pivotal role 
across numerous scientific and engineering disciplines, including seismology, 
acoustics, electromagnetics, and non-destructive testing. While  the media through 
which waves propagate are typically inhomogeneous but static, the advent 
of time-modulated metamaterials has recently attracted significant 
attention due to their ability to control wave behavior in ways unattainable 
with conventional materials
\cite{ammari_cao_zeng2023, ammari_cao_hiltunen_rueff2023, ammari_cao_hiltunen2022}.
Yet the accurate and efficient simulation of wave phenomena in such complex and time-varying media
also poses new and substantial challenges for numerical methods.

The numerical analysis of fully discrete finite element methods for hyperbolic 
partial differential equations has a rich and well-established literature. 
Foundational techniques have been developed to handle the delicate interplay 
between spatial discretization and time integration. A canonical example is the 
second-order wave equation with constant coefficients. For its discretization 
using finite elements in space and the leapfrog scheme in time, a standard 
convergence analysis hinges on energy arguments that exploit the conservation 
of a discrete energy functional. Classical works by Dupont \cite{dupont1973l2} 
established foundational $L^2$ estimates for Galerkin methods, while subsequent 
contributions by Baker \cite{baker1976, baker1976error} extended these results 
to derive optimal-order error estimates by leveraging conservation 
properties---a crucial step for deriving conditional stability under appropriate 
Courant--Friedrichs--Lewy conditions. These techniques have proven remarkably 
successful for autonomous problems where energy conservation can be rigorously 
established at the discrete level.

For wave equations with time-dependent coefficients, the analytical landscape 
becomes considerably more complex. Bales and Serbin 
\cite{bales1984, bales1986higher} made a significant contribution by developing 
and analyzing fully discrete schemes for second-order hyperbolic equations with 
time-dependent coefficients. Their approach achieves high-order accuracy in time 
while accommodating temporal variations in the material parameters. However, the 
methods developed therein are highly specific to the undamped case and cannot be 
extended to the more general setting relevant for applications in industry and 
engineering, which contains damping/gain terms.

Our problem presents two substantial departures from this classical framework. 
First, the material parameters---the mass density and the bulk modulus---depend 
explicitly on time, breaking the autonomous structure of the equation. Second, 
and more fundamentally, the presence of an additional term multiplying the first 
time derivative in the governing equation represents a damping or gain mechanism 
that actively injects or extracts energy from the propagation medium. 
Consequently, the system's natural energy is not conserved, rendering the 
classical energy method---which relies on bounding the error in terms of a 
conserved quantity---inapplicable in its standard form. Moreover, the 
sign-indefinite nature of this term precludes any straightforward energy 
estimate and introduces the possibility of numerical instabilities that must be 
carefully controlled.

To overcome this dual challenge, we develop a two-fold strategy. First, we 
employ a time-dependent projection framework introduced in 
\cite{aljarroudi_grote}, which provides a reference continuous solution with 
desirable regularity properties while naturally incorporating the effect of the 
time-dependent coefficients. This projection is specifically designed to handle 
the non-conservative dynamics inherent to our problem. Second, to analyze the 
fully discrete scheme combining finite elements in space with a hybrid 
leapfrog/Crank--Nicolson time marching method, we introduce a weighted discrete 
norm technique. The primary analytical obstacle arises because the natural inner 
product at each time level is weighted by the reciprocal of the time-varying 
bulk modulus, leading to norm mismatches in the discrete energy identity: terms 
that would normally cancel when summed over time steps no longer do so because 
the weighting changes with each time level. Under the assumption that this 
weighting coefficient is Lipschitz continuous in time and uniformly positive, 
we establish a comparability estimate that quantifies how the norm evolves from 
one time step to the next. This estimate bridges the norm mismatch and restores 
a telescoping structure within a CFL-constrained framework.

Together, the time-dependent projection and the weighted norm technique form a 
cohesive analytical framework that extends the classical convergence analysis to 
a non-autonomous, non-conservative hyperbolic system. This approach enables us 
to rigorously establish conditional stability under a CFL condition and derive 
optimal-order error estimates for the fully discrete scheme, despite the 
energy-injecting nature of the governing dynamics and the evolving material 
properties.

A central challenge in the numerical simulation of time-modulated metamaterials 
is the coexistence of multiple spatial scales: the material parameters oscillate 
in a localized region that typically requires a fine mesh for accuracy, while 
the remainder of the domain can be discretized on a much coarser scale. When 
explicit time-marching schemes are used, the global time-step is dictated by 
the smallest mesh element via the CFL condition, forcing the entire domain to 
advance at the pace of the finest region---a severe and often prohibitive 
inefficiency. Local time-stepping (LTS) methods overcome this bottleneck by 
allowing different parts of the computational domain to advance with their own 
locally appropriate time-step, without sacrificing the explicitness or 
parallelism of the scheme. Starting from the classical leapfrog scheme for the 
undamped wave equation, Diaz and Grote \cite{DiazGrote09} introduced the first 
energy-conserving explicit LTS method for second-order wave equations. This 
framework was subsequently extended by Grote and Mitkova to Maxwell's equations 
\cite{GroteMitkova2010}, to damped wave equations via a leapfrog/Crank--Nicolson 
blending \cite{GroteMitkova2013b}, and to high-order Adams--Bashforth-based LTS 
schemes applicable to both undamped and damped problems 
\cite{GroteMitkova2013}. Further developments include Runge--Kutta-based LTS 
methods of arbitrarily high order \cite{GroteMe2015} and a stabilized 
leapfrog-based LTS scheme \cite{GroteMichelSauter2021} that removes the 
spurious resonances of the original method at certain discrete values of the 
time-step. In the present work, we extend this line of research to the setting 
of wave equations with fully time-dependent coefficients and a gain/loss term, 
deriving and analysing a leapfrog/Crank--Nicolson local time-stepping scheme, 
LF/CN-LTS($p$), which takes $p$ local sub-steps in the refined region per 
global time-step, while preserving second-order accuracy uniformly in $p$.

The remaining part of this work is structured as follows. In Section~2, we 
formulate the acoustic wave equation with time-dependent coefficients and 
introduce the necessary notation and assumptions. Section~3 presents the finite 
element spatial discretization and the semidiscrete problem. In Section~4, we 
develop the fully discrete scheme, combining a leapfrog--Crank--Nicolson 
time-stepping method. The main stability and error estimates are 
derived in Section~5. In Section 6 we derive a fully explicit Crank-Nicolson/leapfrog based local
time-stepping method to overcome any overly stringent stability restriction on the time-step due to 
local mesh refinement. Our numerical experiments in Section~7 validate the theory and illustrate the
usefulness of the local time-stepping method. 

\section{Wave equation in a time-varying medium}
Let $\Omega \subset \R^d$, $d\geq 1$, be an open, bounded Lipschitz-domain 
either convex or with a smooth boundary $\partial\Omega$, and 
let $J = (0, T)$ be a time interval up to a final time $T>0$. We consider the following time-dependent acoustic wave equation:
	\begin{equation}\label{eq:wave}
		\frac{\partial}{\partial t } \left(\frac{1}{\kappa(x,t)} \frac{\partial u(x,t)}{\partial t}\right) - \nabla \cdot \left( \frac{1}{\rho(x,t)} \nabla u(x,t) \right) = f(x,t), \qquad (x, t) \in \Omega \times J
	\end{equation}
	with initial conditions
		\begin{equation}\label{eq:ic}
		u(x,0) = u_0(x), \qquad 
		\frac{\partial }{\partial t }u(x,0)  = v_0(x), \qquad\qquad x \in \Omega
	\end{equation}
	and homogeneous Dirichlet boundary conditions for simplicity. 
	Both the bulk modulus, $\kappa(x,t)>0$, and the density, $\rho(x,t)>0$,
	may vary in space and time and are assumed sufficiently smooth;
	moreover, there exist two positive constants $C_{\star}$ and $C^{\star}$ such that
\begin{equation} 
0 < C_{\star} \leq 1/\kappa(x,t) , \, 1/\rho(x,t) \leq C^{\star}, \qquad\left( x,t \right) \in \Omega \times J.
\end{equation}
Rewriting \eqref{eq:wave} equivalently as
\begin{equation}
\label{eq:kapparho}
\frac{1}{\kappa(x,t)} \frac{\partial^2 u}{\partial t^2} -\frac{\kappa_t(x,t)}{\kappa^{2}(x,t)}  \frac{\partial u}{\partial t}  - \nabla \cdot\left(\frac{1}{\rho(x,t)}\nabla u\right)= f(x,t), \qquad\left( x,t \right) \in \Omega \times J,
\end{equation} 
  leads us to consider in our analysis the following more general form:
\begin{equation} \label{eq:wave_viscoelast}
\frac{1}{\kappa(x,t)} u_{tt} + \mathcal{B}(t) u_{t} + \mathcal{A}(t) u = f(x,t),
\end{equation} 
where $\mathcal{A}(t)$ is a self-adjoint, coercive and linear second-order elliptic partial differential 
%
and $\mathcal{B}(t)$ an arbitrary linear bounded  operator.

\section{Finite Element Space Discretization}

Let $H^{r}(\Omega)$ denote the standard Sobolev space on $\Omega$ with 
norm $\| \phi \|^2_{r} = \sum_{|\alpha| \leq r} \| \partial^\alpha \phi 
\|_{L^2(\Omega)}^2$ and let $H_{0}^{1}(\Omega)$ be the closure of 
$C_{0}^{\infty}(\Omega)$ in $H^1(\Omega)$. The standard $L^2$ inner 
product and norm are denoted by $(\phi,\psi)$ and $\| \phi \| = (\phi, 
\phi)^{1/2}$, respectively.

Given a regular partition of $\Omega$ into simplicial elements of mesh 
size $h>0$, we seek the numerical solution in finite-dimensional 
subspaces $S_h \subset H_{0}^{1}(\Omega)$ parameterized by $h$. We 
assume that $S_h$ has the following standard approximation property: 
there exists a constant $C > 0$, independent of $h$, such that
\begin{equation} \label{eq:approx_prop}
\min_{\chi \in S_{h}} \left( \| v - \chi \| + h \| v - \chi \|_{1} 
\right) \leq C h^{r} \| v \|_{r} \quad \forall\, v \in H_{0}^{1}(\Omega) 
\cap H^{r}(\Omega),
\end{equation}
for $r\geq 2$. Standard ($H^1$-conforming) finite element spaces $S_h$ 
of continuous, piecewise polynomials of degree $r-1$, for instance, 
satisfy \eqref{eq:approx_prop} for a sequence of shape-regular and 
quasi-uniform triangulations.

The semidiscrete finite element approximation to the solution $u$ of 
\eqref{eq:wave} is defined as a map $U_h : [0, T) \rightarrow S_{h}$ 
satisfying
\begin{align}\label{weakeq:wave}
\left( \frac{1}{\kappa(\cdot, t)} U_{h,tt}(t), \chi \right) 
+ \left( a(\cdot, t) \nabla U_h(t), \nabla\chi \right) 
+ \left( b(\cdot, t) U_{h,t}(t), \chi \right) = \left( f(t), \chi \right)
\end{align}
for all $\chi \in S_{h}$ and $t \in J$, where $a(x,t) = 1/\rho(x,t)$ 
and $b(x,t) = -\kappa_t(x,t)/\kappa^{2}(x,t)$, while the subscript $t$ 
denotes partial differentiation with respect to time. Although $a(x,t)$ 
is positive and bounded below away from zero, $b(x,t)$ will generally 
change sign and thus either dampen or amplify the wave energy.

If we let $A(t; \cdot, \cdot)$ and $B(t; \cdot, \cdot)$ denote the 
time-dependent bilinear forms on $H_{0}^{1}(\Omega) \times 
H_{0}^{1}(\Omega)$ associated with the operators $\mathcal{A}(t)$ and 
$\mathcal{B}(t)$, respectively, we can rewrite \eqref{weakeq:wave} 
equivalently as
\begin{align}
\label{eq:weakform}
\left(\frac{1}{\kappa(\cdot, t)}U_{h,tt}(t), \chi\right) 
+ B\left(t; U_{h,t}(t), \chi\right) 
+ A(t; U_h(t), \chi) = (f(t), \chi),
\end{align}
for all $\chi \in S_h$, $t > 0$.

The initial conditions are determined by the Ritz projection 
$R_h : H_0^1(\Omega) \to S_h$ associated with $A(0)$, defined by
\begin{equation}\label{eq:ritz}
  A(0;\, R_h v - v,\, \chi) = 0 \quad \forall\, \chi \in S_h,
\end{equation}
and the $L^2$-projection $\Pi_h : L^2(\Omega) \to S_h$, defined by
\begin{equation}\label{eq:l2proj}
  (\Pi_h v - v,\, \chi) = 0 \quad \forall\, \chi \in S_h.
\end{equation}
We set
\begin{equation}\label{eq:icfem}
  U_h(0) = R_h u_0, \qquad U_{h,t}(0) = \Pi_h v_0,
\end{equation}
which satisfy the approximation bounds
\begin{equation}\label{eq:initial_approx}
  \|R_h u_0 - u_0\|_1 \leq C h^{r-1}\|u_0\|_r, \qquad
  \|\Pi_h v_0 - v_0\| \leq C h^r \|v_0\|_r.
\end{equation}

Let $\{\phi_j\}_{j=1}^J$ be a basis of $S_h$ and expand 
$U_h(t) = \sum_{j=1}^J U_j(t) \phi_j$. Then \eqref{eq:weakform} is 
equivalent to the second-order system
\begin{equation}
\label{eq:semidiscrete_matrix}
M(t) \ddot{U}(t) + B(t) \dot{U}(t) + A(t) U(t) = F(t), \qquad t > 0,
\end{equation}
where $U(t) = (U_1(t),\dots,U_J(t))^T \in \mathbb{R}^J$ and the 
time-dependent matrices are defined by
\begin{align}
(M(t))_{ij} &= \left( \frac{1}{\kappa(\cdot,t)} \phi_j, \phi_i \right), \\
(B(t))_{ij} &= \left( b(\cdot,t) \phi_j, \phi_i \right), \\
(A(t))_{ij} &= \left( a(\cdot,t) \nabla\phi_j, \nabla\phi_i \right), \\
(F(t))_{i}  &= \left( f(t), \phi_i \right),
\end{align}
for $i,j = 1,\dots,J$. The initial conditions \eqref{eq:icfem} 
determine $U(0)$ and $\dot{U}(0)$ as
\begin{align}
  U(0)       &= A(0)^{-1}\,\mathcal{U}_0, \qquad 
               (\mathcal{U}_0)_i = A(0;\, u_0,\, \phi_i), \\
  \dot{U}(0) &= M(0)^{-1}\,\mathcal{V}_0, \qquad 
               (\mathcal{V}_0)_i = (v_0,\, \phi_i),
\end{align}
that is, $U(0)$ is the coefficient vector of $R_h u_0$ and $\dot{U}(0)$ 
is the coefficient vector of $\Pi_h v_0$ in the basis $\{\phi_j\}$.

In our previous work \cite{aljarroudi_grote}, we proved that the 
semidiscrete Galerkin approximation \eqref{eq:weakform} converges to the 
exact solution with optimal order in the energy norm. The proof relies on 
a time-dependent projection $w(t) \in S_h$ of the exact solution $u(t)$, 
defined for $\gamma>0$ a positive and sufficiently large constant, as 
$w(t): [0,T] \to S_h$ is the solution of the first-order differential 
equation
\begin{equation}
\label{TimeDepProj}
(a(\cdot,t) \nabla(w-u), \nabla \chi)
+\gamma(\nabla(w-u)_{t}, \nabla \chi)
+\left(b(\cdot,t)\frac{\partial}{\partial t}(w-u), \chi\right)=0, 
\quad \forall\,\chi \in S_h,\; t > 0,
\end{equation}
with initial condition $w(0) = R_h u_0 \in S_h$, that is,
\begin{equation}
\label{eq:icw}
A(0;\, w(0) - u_0,\, \chi) = 0 \quad \forall\,\chi \in S_h,
\end{equation}
which is consistent with \eqref{eq:ritz}. This projection incorporates 
the gain/loss term $b(x,t)\partial_t u(t)$ from \eqref{weakeq:wave} and 
thus captures the attenuation or amplification present in the true 
solution. By first establishing that $w(t)$ is well-defined and then 
deriving suitable upper bounds for the error between $w(t)$ and $u(t)$, 
we obtained the following optimal convergence result.

\begin{thm} \label{thm:semidisc}
Let $u$ be the solution to \eqref{eq:wave} with $u_t, u_{tt} \in 
L^{\infty}(0,T; H^r(\Omega))$ for $r\geq 2$, and let $U_h(t) \in S_h$ 
be the semidiscrete Galerkin finite element solution of 
\eqref{eq:weakform}. Then there exists a constant $C>0$, independent of 
$h$, such that for all $t \leq T$,
\[
\|u(t) - U_h(t)\|_{L^{\infty}(0,T;\, H^1(\Omega))} \leq C h^{r-1}.
\]
\end{thm}

\section{Leapfrog/Crank-Nicolson time discretization}

Let $N \in \mathbb{N}$ denote the number of time steps, set 
$\Delta t = T/N$, and define the temporal grid points by $t_m = m\Delta t$ 
and $t_{m+1/2} = (m+\tfrac{1}{2})\Delta t$ for $m = 0,1,\dots,N$. 
Correspondingly, we write $f^m = f(t_m)$ and introduce the midpoint 
average
\[
f^{m+1/2} = \tfrac{1}{2}(f^{m+1}+f^m).
\]

The discrete time derivatives are defined via the following 
finite-difference operators:
\begin{align*}
\delta^{2} U^m     &= \frac{1}{(\Delta t)^{2}}
                            \bigl(U^{m+1} - 2U^m + U^{m-1}\bigr), \\[2mm]
\delta U^m         &= \frac{1}{2\Delta t}
                            \bigl(U^{m+1} - U^{m-1}\bigr), \\[2mm]
\delta U^{m+1/2}   &= \frac{1}{\Delta t}
                            \bigl(U^{m+1} - U^m\bigr).
\end{align*}
Thus, the fully discrete Leapfrog/Crank--Nicolson Galerkin approximation 
to \eqref{eq:wave} seeks a sequence $\{U^m\}_{m=0}^N \subset S_h$ 
satisfying
\begin{align} \label{eq:fully-discrete}
\Bigl(\frac{1}{\kappa^{m}}\,\delta^{2} U^m,\,\chi\Bigr)
+\bigl(b^{m}\,\delta U^m,\,\chi\bigr)
+\bigl(a^{m}\,\nabla U^m,\,\nabla\chi\bigr)
= \bigl(f^m,\,\chi\bigr), \qquad \chi \in S_h,
\end{align}
for $m = 1,\dots,N-1$, where
\[
\frac{1}{\kappa^{m}}(x) = \frac{1}{\kappa(x,t_m)}, \quad
b^{m}(x) = b(x,t_m), \quad
a^{m}(x) = \frac{1}{\rho(x,t_m)}.
\]

The scheme is initialized using the same projections as in the 
semidiscrete case \eqref{eq:icfem}:
\begin{equation}\label{eq:ic-fd}
  U^0 = R_h u_0, \qquad
  U^1 = \Pi_h\!\left(u_0 + \Delta t\,v_0
        + \frac{(\Delta t)^2}{2}\,u_{tt}(0)\right),
\end{equation}
where $v_0 = u_t(0)$ and $u_{tt}(0)$ are obtained from the continuous 
problem. The second-order correction in $U^1$ is necessary to initialize 
the leapfrog stencil at full accuracy without requiring the fictitious 
value $U^{-1}$.

For implementation purposes, it is convenient to express 
\eqref{eq:fully-discrete} in matrix form. Let $\{\phi_j\}_{j=1}^J$ 
denote a basis of the finite element space $S_h$, where $J = \dim(S_h)$. 
Expanding the numerical solution as 
\begin{equation}
U^m = \sum_{j=1}^J U_j^m \phi_j \in S_h
\end{equation}
and collecting the degrees of freedom into the vector 
$\vec{U}^m = (U_1^m,\dots,U_J^m)^T \in \mathbb{R}^J$, 
inserting into \eqref{eq:fully-discrete} yields the equivalent 
second-order matrix system
\begin{equation}
\label{eq:matrix}
M^{m} \frac{\vec{U}^{m+1} - 2\vec{U}^m + \vec{U}^{m-1}}{\Delta t^2} 
+ B^{m} \frac{\vec{U}^{m+1} - \vec{U}^{m-1}}{2\Delta t} 
+ A^{m} \vec{U}^m = \vec{F}^m,
\end{equation}
for $m = 1,\dots,N-1$, where $\vec{U}^m \in \mathbb{R}^J$ is the 
vector of degrees of freedom of $U^m$ at time $t_m$. 
The time-dependent matrices and load vector are defined by
\begin{align}
(M^{m})_{ij} &= \left( \frac{1}{\kappa^m} \phi_j, \phi_i \right), \\
(B^{m})_{ij} &= \left( b^m \phi_j, \phi_i \right), \\
(A^{m})_{ij} &= \left( a^m \nabla\phi_j, \nabla\phi_i \right), \\
(\vec{F}^{m})_{i} &= \left( f^m, \phi_i \right),
\end{align}
for $i,j = 1,\dots,J$. Here $U^m \in S_h$ denotes the Galerkin 
approximation as a finite element function, while $\vec{U}^m \in 
\mathbb{R}^J$ denotes its coordinate vector with respect to the 
basis $\{\phi_j\}$; the two are related by 
$U^m = \sum_{j=1}^J (\vec{U}^m)_j\,\phi_j$.

\begin{rmk}
\label{rem:masslumping}
In general, each time-step in \eqref{eq:matrix} requires the solution of a linear system with
the matrix $M^m + (\Delta t /2) B^m$. In fact, each time-step even requires a separate 
matrix factorization due its time-dependence, a rather high price to pay.
However, if $\kappa^m$ and $b^m$ are piecewise constant
inside each element, both $M^m$ and $B^m$ can be approximated by diagonal matrices via 
mass-lumping, and the time-marching scheme becomes truly explicit and inherently parallel. 
\end{rmk}

\subsection{Fully-discrete FE convergence analysis}
We now turn to the convergence analysis of the fully discrete scheme. Using the time-dependent projection \(w(t)\) defined in \eqref{TimeDepProj} evaluated at discrete times \(t_m\), together with the estimates for \(\eta = w - u\) established in our previous work \cite{aljarroudi_grote}, we obtain the following optimal error estimate.

\begin{thm} \label{thm:fullydisc}
Let the solution \(u\) of \eqref{eq:wave} satisfy \(u \in L^{\infty}\left(0, T ; H^r(\Omega)\right)\), \(u_t \in L^2\left(0, T ; H^r(\Omega)\right)\),
\(u_{tt} \in L^2\left(0, T ; H^1(\Omega)\right)\) and \(u_{tttt} \in L^2\left(0, T ; L^2(\Omega)\right)\). Assume that the initial approximations satisfy
\begin{align}\label{eq:initial_approx_thm}
\left\| (w-U)_{\frac1{2}} \right\|_{1}+ \left\| \delta (w-U)_{\frac1{2}}  \right\|_{1} \leq C( h^{r-1}+\Delta t^2).
\end{align}
Then there exists a positive constant \(\sigma\) such that if \(\{U^m\}_{m=0}^N\) is the fully discrete Galerkin approximation defined by \eqref{eq:fully-discrete} with \(U^0, U^1\) chosen as above, it follows that for all \(0<\Delta t<\sigma\),
\begin{align}
\max _{0 \leq m \leq N}\left\|u(t_m)-U^m\right\|_{H^1(\Omega)} = O\left(h^{r-1}+\Delta t^2\right).
\end{align}
\end{thm}

\begin{proof}
From \eqref{TimeDepProj} we infer that for every \(\chi\in S_h\)
\begin{align*}
& \Bigl(\frac1{\kappa^m }\delta^{2} w^m, \chi\Bigr)
+\left(b^m \delta w^m, \chi\right) 
+ \left(a^m \nabla w^m, \nabla \chi\right)
= \left(f(t_m),\chi \right) \\
&\quad + \Bigl(\frac1{\kappa^m} \delta^{2}\eta^m 
+ \frac1{\kappa^m}\sigma^m 
+ b^m \nu^m, \chi\Bigr) 
-\gamma \left( \nabla \eta_t(t_m), \nabla \chi\right),
\end{align*}
where we have set \(\eta^m = w^m - u^m\), 
\(\sigma^m = \delta^2 u^m - u_{tt}(t_m)\), 
and \(\nu^m = \delta w^m - w_t(t_m)\). 
Subtracting this equation from \eqref{eq:fully-discrete} 
and introducing \(\theta^m = w^m - U^m\) yields the error equation
\begin{align} \label{theta_m:eq}
& \Bigl(\frac1{\kappa^m} \delta^2 \theta^m, \chi\Bigr)
+\left(b^m \delta \theta^m, \chi \right)
+\left(a^m \nabla \theta^m, \nabla \chi \right)= \\
& \qquad  \Bigl(\frac1{\kappa^m} \delta^{2}\eta^m 
+ \frac1{\kappa^m}\sigma^m
+ b^m \nu^m, \chi\Bigr) 
-\gamma\left(\nabla \eta_t\left(t_m\right), \nabla \chi \right), \notag
\end{align}
for all \(\chi \in S_h\).

Choosing \(\chi = \delta \theta^m \in S_h\) in \eqref{theta_m:eq} 
we obtain
\begin{align} \label{Theta_m:eq}
& \Bigl(\frac1{\kappa^m} \delta^2 \theta^m, \delta \theta^m\Bigr)
+\left(b^m \delta \theta^m, \delta \theta^m \right)
+\left(a^m \nabla \theta^m, \nabla \delta \theta^m \right)= \\
& \qquad \left(\mathcal{F}^m, \delta \theta^m \right)
-\gamma\left(\nabla \eta_t\left(t_m\right), \nabla \delta \theta^m \right), \notag
\end{align}
where \(\mathcal{F}^m = \frac1{\kappa^m} \delta^2 \eta^m
+\frac1{\kappa^m}\sigma^m+b^m \nu^m\).

We now examine each term in \eqref{Theta_m:eq}. For the first term, 
a direct computation gives
\begin{align}\label{eq:disclap}
\Bigl(\frac1{\kappa^m}\delta^2 \theta^m, \delta \theta^m\Bigr)
=\frac{1}{2 \Delta t^3}\left\{
\left\|\theta^{m+1}-\theta^m\right\|_{\kappa,m}^2
-\left\|\theta^m-\theta^{m-1}\right\|_{\kappa,m}^2
\right\},
\end{align}
where \(\left\| \xi \right\|_{\kappa,m} := \bigl(\frac1{\kappa^m}\xi,\xi\bigr)^{\frac1{2}}\) 
is a norm on \(\Omega\) and 
$c(x,t_m) := \frac1{\kappa(x,t_m)}\cdot$

Next, we establish a comparability result between the norms 
\( \lVert \xi \rVert_{\kappa,m} \) and \( \lVert \xi \rVert_{\kappa,m-1} \).
This step is motivated by the structure of the discrete operator in 
\eqref{eq:disclap}. Our goal is to derive a telescopic cancellation on the 
right-hand side after summation over $m$. Such a cancellation is essential 
for the subsequent estimates, but it does not arise directly in the present 
form and therefore requires a suitable modification. Indeed, without this 
adjustment, one encounters terms of the form
\[
\sum_{l=1}^{m} \bigl( \lVert v_l \rVert_{\kappa,l}^{2} 
- \lVert v_{l-1} \rVert_{\kappa,l}^{2} \bigr) 
\quad \text{with} \quad v_l := \theta^{l+1}- \theta^{l},
\]
which do not telescope due to the mismatch in the norms associated with 
different indices. For that, we use the fact that 
$c : (x,t) \mapsto c(x,t)$ is Lipschitz with respect to $t$ on $\Omega$;
indeed,
\begin{align} \label{compnorms}
\left\| \xi \right\|_{\kappa,m}^{2}
&= ( c(\cdot,t_m)\xi, \xi ) \\
&= \bigl( \bigl\{ c(\cdot,t_{m-1}) 
  + \zeta^c(\cdot)\, L_C\, (t_m - t_{m-1}) \bigr\} \xi, \xi \bigr) \notag\\
&= ( c(\cdot,t_{m-1})\xi, \xi ) 
  + L_C \Delta t\, (\zeta^c(\cdot)\xi,\xi) \notag \\
&\leq \left\| \xi \right\|_{\kappa,m-1}^{2} 
  + L_C \Delta t \left\| \xi \right\|^2, \notag
\end{align}
where $x \mapsto \zeta^c(x)$ satisfies $\lvert \zeta^c(x) \rvert \leq 1$
and $L_C$ is the Lipschitz constant.
Next, using $c(x,t) \ge c_\ast$ for $(x,t) \in \Omega \times (0,T)$, we have
\begin{align*}
\left\| \xi \right\|_{\kappa,m-1}^{2}
= \bigl( c(\cdot,t_{m-1})\xi,\, \xi \bigr)
= \left\| c(\cdot,t_{m-1})^{1/2} \xi \right\|^{2}
\ge c_\ast \left\| \xi \right\|^{2},
\end{align*}
hence
\begin{align}
\left\| \xi \right\|^{2} \leq c_\ast^{-1} \left\| \xi \right\|_{\kappa,m-1}^{2},
\end{align}
which, together with \eqref{compnorms}, yields
\begin{align*}
\left\| \xi \right\|_{\kappa,m}^{2}
\leq \left( 1 + c_\ast^{-1} L_C \Delta t \right)
     \left\| \xi \right\|_{\kappa,m-1}^{2}.
\end{align*}
Therefore, setting $K = c_\ast^{-1} L_C$, we arrive at
\begin{align} \label{comp_m-norms}
\left\| \xi \right\|_{\kappa,m}^{2}
\leq \left( 1 + K \Delta t \right) \left\| \xi \right\|_{\kappa,m-1}^{2}.
\end{align}

Next, applying \eqref{comp_m-norms} to the second term on the right of
\eqref{eq:disclap}, we obtain
\begin{align}\label{ineq:disc_lap}
\Bigl(\tfrac{1}{\kappa^m}\delta^2 \theta^m,\, \delta \theta^m\Bigr)
&\ge \frac{1}{2 \Delta t^3}\Bigl\{
     \left\|\theta^{m+1}-\theta^m\right\|_{\kappa,m}^2
    -\left\|\theta^m-\theta^{m-1}\right\|_{\kappa,m-1}^2
     \Bigr\} \notag\\
&\quad -\frac{K}{2 \Delta t^2}
     \left\|\theta^m-\theta^{m-1}\right\|_{\kappa,m-1}^2.
\end{align}

For the third term on the left of \eqref{Theta_m:eq}, we use 
\begin{align}\label{eq:crank_nicol_approx}
\nabla \theta^m
= \frac{\nabla \theta^{m+\frac{1}{2}}+\nabla \theta^{m-\frac{1}{2}}}{2}
 -\frac{\Delta t^2}{4} \delta^2\nabla\theta^m
\end{align}

indeed, \begin{align} \label{eq:exact_identity_grad}
\frac{\nabla\theta^{m+\frac{1}{2}}+\nabla\theta^{m-\frac{1}{2}}}{2}
\;=\;
\frac{\nabla\theta^{m+1}+2\nabla\theta^{m}+\nabla\theta^{m-1}}{4}
\;=\;
\nabla\theta^{m}+\frac{\Delta t^{2}}{4}\,\delta^{2}\nabla\theta^{m},
\end{align}
We also note that
\begin{align}
\delta \nabla \theta^m
= \frac{\nabla \theta^{m+1}-\nabla \theta^{m-1}}{2 \Delta t}
= \frac{\nabla \theta^{m+\frac{1}{2}}-\nabla \theta^{m-\frac{1}{2}}}{\Delta t}.
\notag
\end{align}
Substituting \eqref{eq:crank_nicol_approx} into the third term on the left
of \eqref{Theta_m:eq} gives
\begin{align} \label{eq:grad_thet}
\bigl(a^m \nabla \theta^m,\, \nabla \delta \theta^m \bigr) 
&= \Bigl(a^m\,
   \frac{\nabla \theta^{m+\frac{1}{2}}+\nabla \theta^{m-\frac{1}{2}}}{2},\;
   \frac{\nabla \theta^{m+\frac{1}{2}}-\nabla \theta^{m-\frac{1}{2}}}{\Delta t}
   \Bigr) \notag\\
   &- \frac{\Delta t^2}{4}\bigl(a^m \delta^{2}\nabla\theta^m,\nabla\delta\theta^m\bigr) \notag \\
&= \frac{1}{2\Delta t} \Bigl[
   \bigl(a^m \nabla \theta^{m+\frac{1}{2}},\,
         \nabla \theta^{m+\frac{1}{2}}\bigr) -
   \bigl(a^m \nabla \theta^{m-\frac{1}{2}},\,
         \nabla \theta^{m-\frac{1}{2}}\bigr)\Bigr]. \notag \\
       & - \frac{\Delta t}{8}\Bigl[\bigl(a^m\nabla\delta\theta^{m+\frac12},\nabla\delta\theta^{m+\frac12}\bigr) - \bigl(a^m\nabla\delta\theta^{m-\frac12},\nabla\delta\theta^{m-\frac12}\bigr)\Bigr].
\end{align}

Since $(x,t) \mapsto a(x,t)$ is Lipschitz in $t$ on $\Omega$, we write
$a(x,t_m) = a(x,t_{m-1}) + \zeta^a(x)\,L_{a}\,\Delta t$,
where $\lvert \zeta^a(x)\rvert \leq 1$ and $L_{a}$ is the Lipschitz
constant.  Inserting this into \eqref{eq:grad_thet} yields
\begin{align} \label{stiff_m-norm}
\bigl(a^m \nabla \theta^m,\, \nabla \delta \theta^m \bigr)
&= \frac{1}{2\Delta t}
   \bigl(a^m \nabla \theta^{m+\frac{1}{2}},\,
         \nabla \theta^{m+\frac{1}{2}}\bigr) -\frac{1}{2\Delta t}
   \bigl(a^{m-1} \nabla \theta^{m-\frac{1}{2}},\,
         \nabla \theta^{m-\frac{1}{2}}\bigr) \notag\\
&\quad
  -\frac{L_a}{2}
   \bigl(\zeta^a(\cdot) \nabla \theta^{m-\frac{1}{2}},\,
         \nabla \theta^{m-\frac{1}{2}}\bigr)  - \frac{\Delta t}{8}\bigl(a^m\nabla\delta\theta^{m+\frac12},\nabla\delta\theta^{m+\frac12}\bigr) \notag\\
        &+ \frac{\Delta t}{8} \bigl(a^{m-1}\nabla\delta\theta^{m-\frac12},\nabla\delta\theta^{m-\frac12}\bigr)  +\frac{L_a\, \Delta \,t ^2 }{8}
   \bigl(\zeta^a(\cdot) \nabla \delta \theta^{m-\frac{1}{2}},\,
         \nabla \delta \theta^{m-\frac{1}{2}}\bigr) 
\end{align}

Finally, for the second term on the left of \eqref{Theta_m:eq},
\begin{align} \label{sec_term}
\left(b^m \delta \theta^m,\, \delta \theta^m \right)
\ge c_{b_{\ast}} \left\| \delta \theta^m \right\|^{2}.
\end{align}

Combining \eqref{ineq:disc_lap}, \eqref{stiff_m-norm}, \eqref{sec_term},
and \eqref{Theta_m:eq} we obtain
\begin{align*}
&\frac{1}{2 \Delta t^3}\Bigl\{
  \left\|\theta^{m+1}-\theta^m\right\|_{\kappa,m}^2
 -\left\|\theta^m-\theta^{m-1}\right\|_{\kappa,m-1}^2
 \Bigr\}
 -\frac{K}{2\Delta t^2}
  \left\|\theta^m-\theta^{m-1}\right\|_{\kappa,m-1}^2 \\
&+\frac{1}{2\Delta t}\Bigl\{
  \bigl(a^m\nabla\theta^{m+\frac{1}{2}},
        \nabla\theta^{m+\frac{1}{2}}\bigr)
 -\bigl(a^{m-1}\nabla\theta^{m-\frac{1}{2}},
        \nabla\theta^{m-\frac{1}{2}}\bigr)
 \Bigr\} \\
 &-\frac{\Delta t}{8}\Bigl\{
  \bigl(a^m\nabla\delta\theta^{m+\frac{1}{2}},
        \nabla\delta\theta^{m+\frac{1}{2}}\bigr)
 -\bigl(a^{m-1}\nabla \delta \theta^{m-\frac{1}{2}},
        \nabla \delta \theta^{m-\frac{1}{2}}\bigr)
 \Bigr\} \\
 &-\frac{L_a}{2}
  \bigl(\zeta^a(\cdot)\nabla\theta^{m-\frac{1}{2}},
        \nabla\theta^{m-\frac{1}{2}}\bigr)+ \frac{L_a\Delta t^2}{8}
  \bigl(\zeta^a(\cdot)\nabla \delta \theta^{m-\frac{1}{2}},
        \nabla \delta \theta^{m-\frac{1}{2}}\bigr) \\
& \leqslant
 - c_{b_{\ast}}\left\|\delta\theta^m\right\|^{2}
 + \bigl(\mathcal{F}^m, \delta\theta^m\bigr) - \gamma\bigl(\nabla\eta_t(t_m), \nabla\delta\theta^m\bigr).
\end{align*}

Multiplying by $2\Delta t$ and summing over $m$ gives
\begin{align*}
&\frac{1}{\Delta t^2}\sum_{l=1}^m\Bigl\{
  \left\|\theta^{l+1}-\theta^{l}\right\|_{\kappa,l}^2
 -\left\|\theta^l-\theta^{l-1}\right\|_{\kappa,l-1}^2
 \Bigr\}
 -\frac{K}{\Delta t}\sum_{l=1}^m
  \left\|\theta^l-\theta^{l-1}\right\|_{\kappa,l-1}^2 \\
&+\sum_{l=1}^m\Bigl\{
  \bigl(a^l\nabla\theta^{l+\frac{1}{2}},
        \nabla\theta^{l+\frac{1}{2}}\bigr)
 -\bigl(a^{l-1}\nabla\theta^{l-\frac{1}{2}},
        \nabla\theta^{l-\frac{1}{2}}\bigr)
 \Bigr\} \\
 &-\frac{\Delta t ^2}{4}\sum_{l=1}^m\Bigl\{
  \bigl(a^l\nabla\delta\theta^{l+\frac{1}{2}},
        \nabla\delta\theta^{l+\frac{1}{2}}\bigr)
 -\bigl(a^{l-1}\nabla \delta\theta^{l-\frac{1}{2}},
        \nabla\delta\theta^{l-\frac{1}{2}}\bigr)
 \Bigr\} \\
&- L_a\Delta t\sum_{l=1}^m
  \bigl(\zeta^a(\cdot)\nabla\theta^{l-\frac{1}{2}},
        \nabla\theta^{l-\frac{1}{2}}\bigr) +  \frac{L_a \Delta t^3}{8}\sum_{l=1}^m
  \bigl(\zeta^a(\cdot)\nabla\delta\theta^{l-\frac{1}{2}},
        \nabla\delta\theta^{l-\frac{1}{2}}\bigr) \\
 &\leqslant
 - 2\Delta t\,c_{b_{\ast}}\sum_{l=1}^m\left\|\delta\theta^l\right\|^2  + 2\Delta t\sum_{l=1}^m\bigl(\mathcal{F}^l, \delta\theta^l\bigr)
 - 2\Delta t\,\gamma\sum_{l=1}^m
   \bigl(\nabla\eta_t(t_l), \nabla\delta\theta^l\bigr).
\end{align*}

Simplifying the telescoping sums, we obtain
\begin{align} \label{ineq:disc_error}
&\frac{1}{\Delta t^2}\left\|\theta^{m+1}-\theta^{m}\right\|_{\kappa,m}^{2}
 -\frac{1}{\Delta t^2}\left\|\theta^{1}-\theta^{0}\right\|_{\kappa,0}^{2}
 -\frac{K}{\Delta t}\sum_{l=0}^{m-1}
  \left\|\theta^{l+1}-\theta^{l}\right\|_{\kappa,l}^2 \notag\\
&+\left\|(a^m)^{1/2}\nabla\theta^{m+\frac{1}{2}}\right\|^2
 -\left\|(a^0)^{1/2}\nabla\theta^{\frac{1}{2}}\right\|^2 - \frac{\Delta t^2}{4}\left\|(a^m)^{1/2}\nabla\delta\theta^{m+\frac{1}{2}}\right\|^2 \notag\\
&+\frac{\Delta t^2}{4}\left\|(a^0)^{1/2}\nabla\delta\theta^{\frac{1}{2}}\right\|^2 - L_a\Delta t\sum_{l=0}^{m-1}
   \bigl(\zeta^a(\cdot)\nabla\theta^{l+\frac{1}{2}},
         \nabla\theta^{l+\frac{1}{2}}\bigr) \notag\\
&+\frac{L_a \Delta t^3}{8}\sum_{l=0}^{m-1}
  \bigl(\zeta^a(\cdot)\nabla\delta\theta^{l+\frac{1}{2}},
        \nabla\delta\theta^{l+\frac{1}{2}}\bigr) \leqslant
 - 2\Delta t\,c_{b_{\ast}}\sum_{l=1}^m\left\|\delta\theta^l\right\|^2
 + 2\Delta t\sum_{l=1}^m\bigl(\mathcal{F}^l, \delta\theta^l\bigr) \notag\\
&\phantom{\leqslant\;}
 - 2\Delta t\,\gamma\sum_{l=1}^m
   \bigl(\nabla\eta_t(t_l), \nabla\delta\theta^l\bigr).
\end{align}
Next, applying Abel's summation formula to the last term on the right of
\eqref{ineq:disc_error}, and using $\Delta t\,\delta\theta^l
= \theta^{l+\frac{1}{2}}-\theta^{l-\frac{1}{2}}$, we get
\begin{align} \label{eq:Abel_summ}
\Delta t\sum_{l=1}^m
  \bigl(\nabla\eta_t(t_l),\, \nabla\delta\theta^l\bigr)
&= \sum_{l=1}^m
   \bigl(\nabla\eta_t(t_l),\,
         \nabla\theta^{l+\frac{1}{2}}-\nabla\theta^{l-\frac{1}{2}}\bigr)
   \notag \\
&= \bigl(\nabla\eta_t(t_m),\, \nabla\theta^{m+\frac{1}{2}}\bigr)
  -\bigl(\nabla\eta_t(t_1),\, \nabla\theta^{\frac{1}{2}}\bigr) \notag \\
&\quad
  -\Delta t\sum_{l=1}^{m-1}
   \Bigl(\frac{\nabla\eta_t(t_{l+1})-\nabla\eta_t(t_l)}{\Delta t},\,
         \nabla\theta^{l+\frac{1}{2}}\Bigr),
\end{align}
where
\[
\left|\frac{\nabla\eta_t(t_{l+1})-\nabla\eta_t(t_l)}{\Delta t}\right|
\leqslant C\left|\nabla\eta_{tt}(t_l)\right|.
\]

Substituting \eqref{eq:Abel_summ} into \eqref{ineq:disc_error} yields
\begin{align}
&\left\|\delta\theta^{m+\frac{1}{2}}\right\|_{\kappa,m}^2
 + \left\|(a^m)^{1/2}\nabla\theta^{m+\frac{1}{2}}\right\|^2 
 - \frac{ \Delta t^2}{4} \left\| (a^m)^{1/2} \nabla\delta\theta^{m+\frac{1}{2}}\right\|^2 
 \leqslant \\
 &\left\|a(\cdot,0)^{1/2}\nabla\theta^{\frac{1}{2}}\right\|^2 -\frac{\Delta t^2}{4}\left\|(a^0)^{1/2}\nabla\delta\theta^{\frac{1}{2}}\right\|^2 
 + \left\|\delta\theta^{\frac{1}{2}}\right\|_{\kappa,0}^2 \notag\\
&\quad + \gamma\left\|\nabla\eta_t(t_1)\right\|^2
 + \gamma\left\|\nabla\theta^{\frac{1}{2}}\right\|^2 + L_a\Delta t\sum_{l=0}^{m-1}\left\|\nabla\theta^{l+\frac{1}{2}}\right\|^2 \notag\\
&+ \frac{L_a \Delta t^3}{8}\sum_{l=0}^{m-1}
  \bigl(\zeta^a(\cdot)\nabla\delta\theta^{l+\frac{1}{2}},
        \nabla\delta\theta^{l+\frac{1}{2}}\bigr) + K\Delta t\sum_{l=0}^{m-1}\left\|\delta\theta^{l+\frac{1}{2}}\right\|_{\kappa,l}^2
 \notag\\
&\quad + (2c_{b_{\ast}}+1)\Delta t\sum_{l=1}^m\left\|\delta\theta^l\right\|^2
 + \Delta t\sum_{l=1}^m\left\|\mathcal{F}^l\right\|^2 \notag\\
&\quad + \frac{\gamma}{\varepsilon}\left\|\nabla\eta_t(t_m)\right\|^2
 + \gamma\varepsilon\left\|\nabla\theta^{m+\frac{1}{2}}\right\|^2 \notag\\
&\quad + \Delta t\,\gamma\,C\sum_{l=1}^m\left\|\nabla\eta_{tt}(t_l)\right\|^2
 + \gamma\Delta t\sum_{l=1}^{m-1}\left\|\nabla\theta^{l+\frac{1}{2}}\right\|^2.
 \notag
\end{align}
Using the definition of $\delta\theta^{l+\frac{1}{2}}$ we have
\begin{align}
\left\|\delta\theta^l\right\|^2
\leq \tfrac{1}{2}\left\|\delta\theta^{l+\frac{1}{2}}\right\|^2
   + \tfrac{1}{2}\left\|\delta\theta^{l-\frac{1}{2}}\right\|^2,
\end{align}
which after summation and rearrangement gives
\begin{align} \label{num_velo_compa}
\Delta t\sum_{l=1}^m\left\|\delta\theta^l\right\|^2
\leq \frac{\Delta t}{2}\left\|\delta\theta^{\frac{1}{2}}\right\|^2
   + \Delta t\sum_{l=1}^{m-1}\left\|\delta\theta^{l+\frac{1}{2}}\right\|^2
   + \frac{\Delta t}{2}\left\|\delta\theta^{m+\frac{1}{2}}\right\|^2.
\end{align}

Combining with the norm equivalence $\|\cdot\|_{\kappa,m}\sim\|\cdot\|$
and boundedness  of  $a(x,t)$ on $\Omega\times(0,T)$ together with
$\lvert\zeta^a\rvert\leq 1$, we arrive at
\begin{align} \label{ineq:pre_cfl_v2}
&\frac{1}{c^{\ast}}\left\|\delta\theta^{m+\frac{1}{2}}\right\|^2
 + c_{\ast}\left\|\nabla\theta^{m+\frac{1}{2}}\right\|^2
  - \frac{ \Delta t^2}{4} \left\| (a^m)^{1/2} \nabla\delta\theta^{m+\frac{1}{2}}\right\|^2  \notag\\
&\leqslant
 \left\|a(\cdot,0)^{1/2}\nabla\theta^{\frac{1}{2}}\right\|^2
 +\frac{\Delta t^2}{4}
   \left\|(a^{0})^{1/2}\nabla\delta\theta^{\frac{1}{2}}\right\|^2
 + \left\|\delta\theta^{\frac{1}{2}}\right\|_{\kappa,0}^2 \notag\\
&\quad + \gamma\left\|\nabla\eta_t(t_1)\right\|^2
 + \gamma\left\|\nabla\theta^{\frac{1}{2}}\right\|^2 + L_a\Delta t\sum_{l=0}^{m-1}\left\|\nabla\theta^{l+\frac{1}{2}}\right\|^2\notag\\
&\quad  + \frac{L_a\,\Delta t^3}{4}\sum_{l=0}^{m-1}
   \left\|\nabla\delta\theta^{l+\frac{1}{2}}\right\|^2
 + \frac{K}{c_{\ast}}\Delta t\sum_{l=0}^{m-1}
   \left\|\delta\theta^{l+\frac{1}{2}}\right\|^2 \notag\\
&\quad + \Delta t\sum_{l=1}^m\left\|\mathcal{F}^l\right\|^2
 + (2c_{b_{\ast}}+1)\Delta t\sum_{l=1}^{m-1}
   \left\|\delta\theta^{l+\frac{1}{2}}\right\|^2 \notag\\
&\quad + \frac{\gamma}{\varepsilon}\left\|\nabla\eta_t(t_m)\right\|^2
 + \gamma\varepsilon\left\|\nabla\theta^{m+\frac{1}{2}}\right\|^2 \notag\\
&\quad + \Delta t\,\gamma\,C\sum_{l=1}^m\left\|\nabla\eta_{tt}(t_l)\right\|^2
 + \gamma\Delta t\sum_{l=1}^{m-1}\left\|\nabla\theta^{l+\frac{1}{2}}\right\|^2
 \notag\\
&\quad + (2c_{b_{\ast}}+1)\frac{\Delta t}{2}
   \left\|\delta\theta^{\frac{1}{2}}\right\|^2
 + \Bigl(c_{b_{\ast}}+\tfrac{1}{2}\Bigr)\Delta t
   \left\|\delta\theta^{m+\frac{1}{2}}\right\|^2.
\end{align}

Rearranging terms yields
\begin{align} \label{Gronwal_struc}
&\Bigl(\frac{1}{c^{\ast}}-\Bigl(c_{b_{\ast}}+\tfrac{1}{2}\Bigr)\Delta t\Bigr)
 \left\|\delta\theta^{m+\frac{1}{2}}\right\|^2
 +(c_{\ast}-\gamma\varepsilon)\left\|\nabla\theta^{m+\frac{1}{2}}\right\|^2 - \frac{C^{\ast}}{4}\Delta t^2
   \left\| \nabla\delta\theta^{m+\frac{1}{2}}\right\|^2
 \leqslant \notag\\
& \tilde{\mathcal{E}}_0^2 + (L_a+\gamma)\Delta t\sum_{l=1}^{m-1}\left\|\nabla\theta^{l+\frac{1}{2}}\right\|^2
 + (Kc^{\ast}+2c_{b_{\ast}}+1)\Delta t\sum_{l=1}^{m-1}
   \left\|\delta\theta^{l+\frac{1}{2}}\right\|^2 \notag\\
&\quad + \frac{L_a}{4}\,\Delta t^3\sum_{l=1}^{m-1}
   \left\|\nabla\delta\theta^{l+\frac{1}{2}}\right\|^2 + \Delta t\sum_{l=1}^m\left\|\mathcal{F}^l\right\|^2
 + \frac{\gamma}{\varepsilon}\left\|\nabla\eta_t(t_m)\right\|^2
 + \Delta t\,\gamma\,C\sum_{l=1}^m\left\|\nabla\eta_{tt}(t_l)\right\|^2,
\end{align}
where
\begin{align}
\tilde{\mathcal{E}}_0^2
&= \left\|a(\cdot,0)^{1/2}\nabla\theta^{\frac{1}{2}}\right\|^2
 + \left\|\delta\theta^{\frac{1}{2}}\right\|_{\kappa,0}^2
 + \gamma\left\|\nabla\eta_t(t_1)\right\|^2
 + (\gamma+L_a\Delta t)\left\|\nabla\theta^{\frac{1}{2}}\right\|^2 \notag\\
&\quad
 + \bigl(2c_{b_{\ast}}+1+Kc^{\ast}\bigr)\frac{\Delta t}{2}
   \left\|\delta\theta^{\frac{1}{2}}\right\|^2 + \frac{\Delta t^2}{4}
   \left\|(a^{0})^{1/2}\nabla\delta\theta^{\frac{1}{2}}\right\|^2 + \frac{L_a\,\Delta t^3}{4}
   \left\|\nabla\delta\theta^{\frac{1}{2}}\right\|^2 
\end{align}
By \eqref{eq:initial_approx} and Proposition~4.2 in \cite{aljarroudi_grote}
with $k=1$, we have $\tilde{\mathcal{E}}_0^2 = \mathcal{O}(h^{2r-2}+\Delta t^4)$. \\

Next, the inverse inequality states that on a quasi-uniform family of triangulations$ \{\mathcal{T}_h\}_{h>0}$, there exists $C_{\mathrm{inv}}>0$ independent of $h$, with
\begin{align} \label{eq:inverse_ineq}
\|\nabla\chi\| \leq C_{\mathrm{inv}}\, h^{-1} \|\chi\|,
\qquad \chi \in S_h,
\end{align}
Applied to $\chi = \delta\theta^{m+\frac12}\in S_h$:
\begin{align} \label{eq:absorb_left}
\frac{C^{\ast}}{4}\,\Delta t^2
\left\|\nabla\delta\theta^{m+\frac{1}{2}}\right\|^2
\;\leq\;
\frac{C^{\ast}C_{\mathrm{inv}}^2}{4}\,\frac{\Delta t^2}{h^2}
\left\|\delta\theta^{m+\frac{1}{2}}\right\|^2
\end{align}

so that the entire left-hand side of \eqref{Gronwal_struc} is bounded
from below by
\begin{align} \label{eq:phi_lower_bound}
\varphi_h(\Delta t)
\left\|\delta\theta^{m+\frac{1}{2}}\right\|^{2}
+ (c_{\ast}-\gamma\varepsilon)
\left\|\nabla\theta^{m+\frac{1}{2}}\right\|^{2},
\end{align}
where the \emph{coercivity function}
$\varphi_h : [0,\infty) \to \mathbb{R}$ is defined by
\begin{align} \label{eq:def_phi}
\varphi_h(\Delta t)
\;:=\;
\frac{1}{c^{\ast}}
\;-\;
\Bigl(c_{b_{\ast}}+\tfrac{1}{2}\Bigr)\,\Delta t
\;-\;
\frac{C^{\ast}C_{\mathrm{inv}}^{2}}{4\,h^{2}}\,\Delta t^{2}.
\end{align}
The function $\varphi_h$ is a concave quadratic polynomial in
$\Delta t$. \\
 Next , the admissible time steps are characterized by the
following lemma.

\begin{lem} \label{lem:cfl}
Let $\alpha\in(0,1)$ and set
\begin{align} \label{eq:sharp_root}
\overline{\Delta t}(h,\alpha)
\;:=\;
\frac{2(1-\alpha)/c^{\ast}}
{\;c_{b_{\ast}}+\dfrac{1}{2}
+\sqrt{\Bigl(c_{b_{\ast}}+\dfrac{1}{2}\Bigr)^{2}
+\dfrac{(1-\alpha)\,C^{\ast}C_{\mathrm{inv}}^{2}}{c^{\ast}\,h^{2}}}\;}
\;>\;0.
\end{align}
Then
\begin{align} \label{eq:phi_level_set}
\Bigl\{\,\Delta t\geq 0 \;:\;
\varphi_h(\Delta t)\geq \frac{\alpha}{c^{\ast}}\,\Bigr\}
\;=\;
\bigl[\,0,\;\overline{\Delta t}(h,\alpha)\,\bigr].
\end{align}
Moreover, as $h\to 0$,
\begin{align} \label{eq:cfl_asymptotics}
\overline{\Delta t}(h,\alpha)
\;=\;
\frac{2h}{C_{\mathrm{inv}}}
\sqrt{\frac{1-\alpha}{c^{\ast}C^{\ast}}}
\;+\;\mathcal{O}(h^{2}).
\end{align}
\end{lem}

\begin{proof}
Since $\varphi_h(0)=1/c^{\ast}>\alpha/c^{\ast}$ and
$\varphi_h'(\Delta t)
=-(c_{b_{\ast}}+\tfrac{1}{2})
-\tfrac{C^{\ast}C_{\mathrm{inv}}^{2}}{2h^{2}}\,\Delta t<0$
for $\Delta t\geq 0$, the function $\varphi_h$ is continuous and
strictly decreasing on $[0,\infty)$ with
$\varphi_h(\Delta t)\to-\infty$ as $\Delta t\to\infty$. By the
intermediate value theorem there exists a unique
$\overline{\Delta t}>0$ with
$\varphi_h(\overline{\Delta t})=\alpha/c^{\ast}$, and by monotonicity
the super-level set in \eqref{eq:phi_level_set} equals
$[0,\overline{\Delta t}]$. The value of $\overline{\Delta t}$ is the
positive root of the quadratic equation
\begin{align*}
\frac{C^{\ast}C_{\mathrm{inv}}^{2}}{4h^{2}}\,\Delta t^{2}
+\Bigl(c_{b_{\ast}}+\tfrac{1}{2}\Bigr)\Delta t
-\frac{1-\alpha}{c^{\ast}}
\;=\;0,
\end{align*}
Finally,
\eqref{eq:cfl_asymptotics} follows from \eqref{eq:sharp_root} since
the square root in the denominator behaves as
$C_{\mathrm{inv}}\sqrt{(1-\alpha)/(c^{\ast})}\,
\sqrt{C^{\ast}}\,h^{-1}\bigl(1+\mathcal{O}(h^{2})\bigr)$ as
$h\to 0$.
\end{proof}

Lemma~\ref{lem:cfl} shows that the coercivity of
\eqref{eq:phi_lower_bound} is guaranteed (choosing $\varepsilon=c_{\ast}/(2\gamma)$ for the second term in \eqref{eq:phi_lower_bound}), uniformly in $h$, $\Delta t$
and $m$, precisely on a step-size interval whose length is
proportional to $h$.
\begin{corollary} \label{cor:cfl}
Let $\alpha\in(0,1)$ and assume the CFL condition
\begin{align} \label{eq:CFL}
\Delta t \;\leq\; \sigma(h) \;:=\;
\min\left\{
\frac{1-\alpha}{2c^{\ast}\bigl(c_{b_{\ast}}+\tfrac{1}{2}\bigr)}\,,\;\;
\frac{h}{C_{\mathrm{inv}}}
\sqrt{\frac{2(1-\alpha)}{c^{\ast}C^{\ast}}}
\right\}.
\end{align}
Then $\sigma(h)\leq\overline{\Delta t}(h,\alpha)$ and, in particular,
\begin{align} \label{eq:coercivity_final}
\varphi_h(\Delta t)\;\geq\;\frac{\alpha}{c^{\ast}}
\qquad\text{for all } 0<\Delta t\leq\sigma(h).
\end{align}
\end{corollary}

\begin{proof}
Under \eqref{eq:CFL} each condition holds simultaneously:
$(c_{b_{\ast}}+\tfrac12)\Delta t\leq(1-\alpha)/(2c^{\ast})$ and
$\tfrac{C^{\ast}C_{\mathrm{inv}}^{2}}{4h^{2}}\Delta t^{2}
\leq(1-\alpha)/(2c^{\ast})$. Summing the two bounds and inserting
them into \eqref{eq:def_phi} yields
$\varphi_h(\Delta t)\geq 1/c^{\ast}-(1-\alpha)/c^{\ast}
=\alpha/c^{\ast}$, which proves \eqref{eq:coercivity_final}; the
inclusion $\sigma(h)\leq\overline{\Delta t}(h,\alpha)$ then follows
from \eqref{eq:phi_level_set}.
\end{proof}

\begin{rmk} \label{rem:cfl_sharp}
By \eqref{eq:cfl_asymptotics}, for $h$
sufficiently small the restriction \eqref{eq:CFL} takes the familiar
form $\Delta t\leq \nu h$ with
$\nu=C_{\mathrm{inv}}^{-1}\sqrt{2(1-\alpha)/(c^{\ast}C^{\ast})}$.
\end{rmk}

Under \eqref{eq:CFL}, the same inverse estimate
\eqref{eq:inverse_ineq} applied termwise also controls the third term
on the right of \eqref{Gronwal_struc}:
\begin{align} \label{eq:absorb_sum}
\frac{L_a\,\Delta t^{3}}{4}
\sum_{l=1}^{m-1}\left\|\nabla\delta\theta^{l+\frac{1}{2}}\right\|^{2}
\;\leq\;
\frac{L_a C_{\mathrm{inv}}^{2}}{4}\,
\frac{\Delta t^{2}}{h^{2}}\;
\Delta t\sum_{l=1}^{m-1}
\left\|\delta\theta^{l+\frac{1}{2}}\right\|^{2}
\;\leq\;
\frac{L_a(1-\alpha)}{2\,c^{\ast}C^{\ast}}\;
\Delta t\sum_{l=1}^{m-1}
\left\|\delta\theta^{l+\frac{1}{2}}\right\|^{2},
\end{align}
so that this contribution may be combined with the second sum on the
right of \eqref{Gronwal_struc}. Choosing finally
$\varepsilon=c_{\ast}/(2\gamma)$, so that
$c_{\ast}-\gamma\varepsilon=c_{\ast}/2$, and invoking
\eqref{eq:coercivity_final}, inequality \eqref{Gronwal_struc} reduces,
for all $0<\Delta t\leq\sigma(h)$, to
\begin{align} \label{final_gronw_structure}
\frac{\alpha}{c^{\ast}}
\left\|\delta\theta^{m+\frac{1}{2}}\right\|^{2}
+\frac{c_{\ast}}{2}
\left\|\nabla\theta^{m+\frac{1}{2}}\right\|^{2}
&\leqslant \tilde{\mathcal{E}}_0^2
+ C\Delta t\sum_{l=1}^{m-1}
\left\|\nabla\theta^{l+\frac{1}{2}}\right\|^{2}
+ C\Delta t\sum_{l=1}^{m-1}
\left\|\delta\theta^{l+\frac{1}{2}}\right\|^{2} \notag\\
&\quad
+ \Delta t\sum_{l=1}^{m}\left\|\mathcal{F}^{l}\right\|^{2}
+ \frac{2\gamma^{2}}{c_{\ast}}
\left\|\nabla\eta_t(t_m)\right\|^{2}
+ C\,\gamma\,\Delta t\sum_{l=1}^{m}
\left\|\nabla\eta_{tt}(t_l)\right\|^{2},
\end{align}
where $C$ denotes a generic constant depending only on $c_{\ast}$,
$c^{\ast}$, $C^{\ast}$, $c_{b_{\ast}}$, $L_a$, $K$ and $\gamma$, but
not on $h$, $\Delta t$ or $m$. Since the sums on the right of
\eqref{final_gronw_structure} extend only up to $l=m-1$, the discrete
Gronwall lemma applies without any further restriction on $\Delta t$.

Next we estimate $\left\|\mathcal{F}^l\right\|^2$.  By definition,
\begin{align} \label{ineq:proj_terms}
\left\|\mathcal{F}^l\right\|^2
\leq \frac{1}{c_{\ast}}\left\|\delta^{2}\eta^l\right\|^2
   + \frac{1}{c_{\ast}}\left\|\sigma^l\right\|^2
   + \left\|\nu^l\right\|^2.
\end{align}
The following lemma estimates the last two terms; the first follows from
part~(ii) and Proposition~4.2 in \cite{aljarroudi_grote} with $k=2$.

\begin{lem} \label{est_proj}
\begin{enumerate}
\item[(i)] Let $w$ be the time-dependent projector defined in
\eqref{TimeDepProj} and suppose $w_{ttt}\in L^\infty(0,T;L^2(\Omega))$.
Then
\[
\|\delta w^m - w_t(t_m)\|
\le C\,\Delta t^2\,\|w_{ttt}\|_{L^\infty(0,T;\,L^2(\Omega))}.
\]
\item[(ii)] Assume $u_{tttt}\in L^\infty(0,T;L^2(\Omega))$.  Then
\[
\|u_{tt}(t_m) - \delta^2 u^m\|
\le C\,\Delta t^2\,\|u_{tttt}\|_{L^\infty(0,T;\,L^2(\Omega))}.
\]
\end{enumerate}
\end{lem}

The proof follows from standard Taylor expansions with integral remainders
and is given in the Appendix.  Using this lemma with the estimates for $\eta$
from \cite{aljarroudi_grote} gives
\begin{align} \label{proj_disc_estimate}
\Delta t\sum_{l=1}^m\left\|\mathcal{F}^l\right\|^2
\leq C(h^{2r-2}+\Delta t^4),
\end{align}
where we used $m\Delta t\leq N\Delta t=T$, absorbed into $C$.

For the last two terms on the right of \eqref{final_gronw_structure} we use,
respectively, Proposition~4.2 in \cite{aljarroudi_grote} with $k=1$ and the
estimate
\begin{align} \label{disc_err_projec}
\Delta t\sum_{l=1}^m\left\|\nabla\eta_{tt}(t_l)\right\|^2
\leq C\left\|\nabla\eta_{tt}\right\|_{L^2(0,T;\,L^2(\Omega))}^2
\leq Ch^{2r-2},
\end{align}
where Proposition~4.2 in \cite{aljarroudi_grote} is applied again in the
second inequality.

Inserting \eqref{proj_disc_estimate} and \eqref{disc_err_projec} into
\eqref{final_gronw_structure} yields
\begin{align} \label{err_ineq_Gronw}
\frac{\alpha}{c^{\ast}}\left\|\delta\theta^{m+\frac{1}{2}}\right\|^2
+\frac{c_{\ast}}{2}\left\|\nabla\theta^{m+\frac{1}{2}}\right\|^2
&\leqslant \mathcal{O}(h^{2r-2}+\Delta t^4) \notag\\
&\quad+ C\Delta t\sum_{l=1}^{m-1}\left\|\nabla\theta^{l+\frac{1}{2}}\right\|^2
  + C\Delta t\sum_{l=1}^{m-1}\left\|\delta\theta^{l+\frac{1}{2}}\right\|^2.
\end{align}

Applying the discrete Gronwall lemma and dropping the first positive term on
the left gives
\begin{align}
\left\|\theta^m\right\|_{H^1(\Omega)}^2 \leq C(h^{2r-2}+\Delta t^4).
\end{align}
Which  completes the proof.
\end{proof}


\section{Local Time-Stepping}
When combined with mass-lumping (or a discontinuous Galerkin FE discretization), the leapfrog/Crank-Nicolson (LF-CN) method \eqref{eq:matrix}  is not only easy to implement but also also highly efficient, because it is truly explicit and avoids the solution of any linear system. Still, in the presence of local mesh refinement, the CFL stability condition will impose a tiny time-step across the entire domain, dictated by the few smallest elements in the mesh. To overcome this bottleneck, we now propose a local time-stepping (LTS) strategy that allows different regions to advance with different time steps according to their local mesh resolution while maintaining stability and accuracy without sacrificing the explicitness of the LF-CN scheme. Thus we shall extend the original LF/CN-LTS method for the static case \cite{GroteMitkova2013b} to wave equations with time-dependent coefficients including damping and driving. In doing so, we always assume that
the two matrices $M^m$ and $B^m$ are essentially diagonal thanks to mass-lumping (or a discontinuous Galerkin FE discretization) -- see Remark \ref{rem:masslumping}.

%
%
%

Hence we consider the ordinary differential equation \eqref{eq:semidiscrete_matrix} from the semi-discrete Galerkin FE approximation, pre-multiplied by the diagonal matrix $M(t)^{-1}$:
\begin{align}
\frac{d^2\mathbf{u}}{dt^2} + \mathbf{D}(t)\frac{d\mathbf{u}}{dt} + \mathbf{A}(t)\mathbf{u} = \mathbf{0},
\label{eq:ode_system}
\end{align}
where $\mathbf{A}(t) \in \mathbb{R}^{N \times N}$ is a sparse matrix and $\mathbf{D}(t) \in \mathbb{R}^{N \times N}$ a diagonal matrix, both with smoothly varying entries bounded above and below away from zero. Here we have also set the
right-hand side to zero for simplicity of the exposition while focusing on the novel time-varying aspect of the medium. The inclusion of a nonzero forcing is straightforward -- see \cite{GroteMitkova2010, GroteMitkova2013b} for details.

The following lemma will prove key for the derivation of the LTS algorithm:

\begin{lem}
\label{lem:adapted_lemma4}
The exact solution $\mathbf{u}(t)$ of \eqref{eq:ode_system} satisfies the following identity:
\begin{align}
&\mathbf{u}(t+\Delta t) - 2\mathbf{u}(t) + \mathbf{u}(t-\Delta t) \nonumber \\
&\qquad + \frac{\Delta t}{2}\,\mathbf{D}(t)\bigl[\mathbf{u}(t+\Delta t) - \mathbf{u}(t-\Delta t)\bigr] \nonumber \\
&\qquad = -\Delta t^2\int_{-1}^{1}(1-|\theta|)\,\mathbf{A}(t+\theta\Delta t)\mathbf{u}(t+\theta\Delta t)\,d\theta
+ \mathcal{O}(\Delta t^4).
\label{eq:lemma4_identity}
\end{align}
\end{lem}

\begin{proof}
See Appendix.
\end{proof}
%
%
%

Next, we partition the degrees of freedom into 'coarse' and 'fine' regions', each is associated with its mesh size 
$H_{\rm coarse}$ and $h_{\rm fine}$, respectively. To do so, let $\mathbf{P}$ denote a diagonal matrix with entries
\begin{align}
P_{ii} = 
\begin{cases}
1, & \text{if degree of freedom } i \text{ lies in the refined region}, \\
0, & \text{otherwise}.
\end{cases}
\label{eq:projection_matrix}
\end{align}
Hence the solution vector $\mathbf{u}(t)$ splits into
\begin{align}
\mathbf{u} = (\mathbf{I}-\mathbf{P})\mathbf{u} + \mathbf{P}\mathbf{u} = \mathbf{u}^{\mathrm{coarse}} + \mathbf{u}^{\mathrm{fine}}.
\label{eq:decomposition}
\end{align}

We now apply Lemma \ref{lem:adapted_lemma4} and use the coarse/fine splitting \eqref{eq:decomposition}
inside the integrand and approximate the coarse part as slowly varying in time, that is, as
\begin{align}
\mathbf{A}(t+\theta\Delta t)(\mathbf{I}-\mathbf{P})\mathbf{u}(t+\theta\Delta t)
\approx \mathbf{A}(t)(\mathbf{I}-\mathbf{P})\mathbf{u}(t).
\label{eq:coarse_approximation}
\end{align}
From a Taylor expansion together with the symmetry of the function $1 - |\theta|$ over the interval $[-1,1]$,
we thus obtain
\begin{align}
&\mathbf{u}(t+\Delta t) - 2\mathbf{u}(t) + \mathbf{u}(t-\Delta t) \nonumber \\
&\qquad + \frac{\Delta t}{2}\mathbf{D}(t)\bigl[\mathbf{u}(t+\Delta t)-\mathbf{u}(t-\Delta t)\bigr] \nonumber \\
&\qquad = \Delta t^2\mathbf{w}(t)
- \Delta t^2\int_{-1}^{1}(1-|\theta|)\,\mathbf{A}(t+\theta\Delta t)\mathbf{P}\mathbf{u}(t+\theta\Delta t)\,d\theta + O(\Delta t^4),
\label{eq:coarse_fine_split}
\end{align}
with
\begin{align}
\mathbf{w}(t) := -\mathbf{A}(t)(\mathbf{I}-\mathbf{P})\mathbf{u}(t).
\label{eq:w_definition}
\end{align}

Given the values of $\mathbf{u}(t_n-\Delta t)$ and $\mathbf{u}(t_n)$ at any time $t = t_n$, we need to compute the right-hand side of \eqref{eq:coarse_fine_split} to advance the solution up to $t_n+\Delta t$. 
%
To do so, we consider for any fixed time $t_n$ the auxiliary problem
on $\tau \in [-\Delta t, \Delta t]$:
\begin{align}
&\widetilde{\mathbf{u}}''(\tau) + \mathbf{D}(t_n+\tau)\widetilde{\mathbf{u}}'(\tau)
= \mathbf{w}_n - \mathbf{A}(t_n+\tau)\mathbf{P}\widetilde{\mathbf{u}}(\tau),
\label{eq:auxiliary_problem} \\
&\widetilde{\mathbf{u}}(0) = \mathbf{u}_n, \qquad \widetilde{\mathbf{u}}'(0) = \mathbf{v}_n.
\label{eq:auxiliary_initial}
\end{align}
Let $\widetilde{\mathbf{u}}^+(\tau)$ and $\widetilde{\mathbf{u}}^-(\tau)$ denote the two separate 
forward and backward branches, 
\begin{align}
\widetilde{\mathbf{u}}^+(\tau) := \widetilde{\mathbf{u}}(\tau), 
\quad \tau \in [0, \Delta t],
\qquad
\widetilde{\mathbf{u}}^-(\tau) := \widetilde{\mathbf{u}}(-\tau), 
\quad \tau \in [0, \Delta t].
\label{eq:forward_backward_def}
\end{align}
The forward branch $\widetilde{\mathbf{u}}^+$ also satisifies \eqref{eq:auxiliary_problem} whereas the backward branch $\widetilde{\mathbf{u}}^-$ satisfies
\begin{align}
\widetilde{\mathbf{u}}^{-\prime\prime}(\tau) 
- \mathbf{D}(t_n-\tau)\widetilde{\mathbf{u}}^{-\prime}(\tau)
= \mathbf{w}_n - \mathbf{A}(t_n-\tau)\mathbf{P}\widetilde{\mathbf{u}}^-(\tau),
\label{eq:backward_ode}
\end{align}
while both branches share the initial value 
$\widetilde{\mathbf{u}}^+(0) = \widetilde{\mathbf{u}}^-(0) = \mathbf{u}_n$, 
yet with opposite initial velocities:
\begin{align}
\widetilde{\mathbf{u}}^{+\prime}(0) = -\widetilde{\mathbf{u}}^{-\prime}(0) 
=: \mathbf{v}_n 
\label{eq:opposite_velocities}
\end{align}

We now apply Lemma~\ref{lem:adapted_lemma4} to $\widetilde{\mathbf{u}}(\tau)$ on 
$[-\Delta t, \Delta t]$ and use $\widetilde{\mathbf{u}}(\pm\Delta t) 
= \widetilde{\mathbf{u}}^\pm(\Delta t)$ to obtain
\begin{align}
&\widetilde{\mathbf{u}}^+(\Delta t) + \widetilde{\mathbf{u}}^-(\Delta t)
+ \frac{\Delta t}{2}\mathbf{D}(t_n)
\bigl[\widetilde{\mathbf{u}}^+(\Delta t) - \widetilde{\mathbf{u}}^-(\Delta t)\bigr]
\nonumber \\
&\quad = 2\mathbf{u}_n 
+ \Delta t^2\mathbf{w}_n
- \Delta t^2\int_{-1}^{1}(1-|\theta|)\,
\mathbf{A}(t_n+\theta\Delta t)\mathbf{P}\widetilde{\mathbf{u}}(\theta\Delta t)
\,d\theta + \mathcal{O}(\Delta t^4).
\label{eq:auxiliary_lemma}
\end{align}
Comparison of  \eqref{eq:auxiliary_lemma} with \eqref{eq:coarse_fine_split} 
then yields the fundamental relation
\begin{align}
&\mathbf{u}(t_n+\Delta t) + \mathbf{u}(t_n-\Delta t)
+ \frac{\Delta t}{2}\mathbf{D}_n
\bigl[\mathbf{u}(t_n+\Delta t) - \mathbf{u}(t_n-\Delta t)\bigr]
\nonumber \\
&\quad =
\widetilde{\mathbf{u}}^+(\Delta t) + \widetilde{\mathbf{u}}^-(\Delta t)
+ \frac{\Delta t}{2}\mathbf{D}_n
\bigl[\widetilde{\mathbf{u}}^+(\Delta t) - \widetilde{\mathbf{u}}^-(\Delta t)\bigr]
+ \mathcal{O}(\Delta t^4).
\label{eq:comparison_identity}
\end{align}

To advance the solution from $t_n$ to $t_{n+1} = t_n + \Delta t$, 
we shall therefore compute $\widetilde{\mathbf{u}}^\pm(\Delta t)$ by solving 
\eqref{eq:auxiliary_problem} numerically for each branch separately and then
recover $\mathbf{u}_{n+1}$ via
\begin{align}
\bigl(\mathbf{I}+\tfrac{\Delta t}{2}\mathbf{D}_n\bigr)\mathbf{u}_{n+1}
= -\bigl(\mathbf{I}-\tfrac{\Delta t}{2}\mathbf{D}_n\bigr)\mathbf{u}_{n-1}
+ \widetilde{\mathbf{u}}^+(\Delta t) + \widetilde{\mathbf{u}}^-(\Delta t)
+ \frac{\Delta t}{2}\mathbf{D}_n
\bigl[\widetilde{\mathbf{u}}^+(\Delta t) - \widetilde{\mathbf{u}}^-(\Delta t)\bigr].
\label{eq:update_formula}
\end{align}

For the numerical solution of \eqref{eq:auxiliary_problem} separately on the forward interval 
$[0, \Delta t]$ for $\widetilde{\mathbf{u}}^+$ and on the backward interval 
$[-\Delta t, 0]$ for $\widetilde{\mathbf{u}}^-$, we use the LF-CN scheme with (local)
time-step $\Delta\tau = \Delta t/p$, where $p$ is determined by the ratio
\begin{align}
p = \left\lceil \frac{H_{\mathrm{coarse}}}{h_{\mathrm{fine}}} \right\rceil .
\label{eq:refinement_parameter}
\end{align}

%
%
%
%

Since the coefficients $\mathbf{D}(t)$ and $\mathbf{A}(t)$ are time-varying, the 
forward branch uses coefficients evaluated at $t_n + m\Delta\tau$ and the 
backward branch uses coefficients evaluated at $t_n - m\Delta\tau$:
\begin{align}
\mathbf{D}_m &= \mathbf{D}(t_n + m\Delta\tau), \quad
\mathbf{A}_m  = \mathbf{A}(t_n + m\Delta\tau), \\
\mathbf{D}_{-m} &= \mathbf{D}(t_n - m\Delta\tau), \quad
\mathbf{A}_{-m} = \mathbf{A}(t_n - m\Delta\tau).
\label{eq:discrete_notation}
\end{align}
For $m = 0,\ldots,p$, we denote the numerical approximations by $\widetilde{\mathbf{u}}_m^+ \approx \widetilde{\mathbf{u}}^+(\tau_m)$ 
and $\widetilde{\mathbf{u}}_m^- \approx \widetilde{\mathbf{u}}^-(\tau_m)$
with $\tau_m = m\Delta\tau$.
Clearly, both branches share the same value at $m = 0$:
\begin{align}
\widetilde{\mathbf{u}}_0^+ = \widetilde{\mathbf{u}}_0^- = \mathbf{u}_n.
\end{align}
To compute the first time-step of either branch at $m = 1$, we apply a Taylor expansion at $\tau = 0$ while using \eqref{eq:auxiliary_problem} and the initial conditions
%
\eqref{eq:opposite_velocities}:
\begin{align}
\widetilde{\mathbf{u}}_1^+
&= \mathbf{u}_n + \Delta\tau\,\mathbf{v}_n
+ \frac{\Delta\tau^2}{2}\bigl[
\mathbf{w}_n - \mathbf{A}_n\mathbf{P}\mathbf{u}_n - \mathbf{D}_n\mathbf{v}_n
\bigr] + \mathcal{O}(\Delta\tau^3),
\label{eq:forward_init_correct} \\
\widetilde{\mathbf{u}}_1^-
&= \mathbf{u}_n - \Delta\tau\,\mathbf{v}_n
+ \frac{\Delta\tau^2}{2}\bigl[
\mathbf{w}_n - \mathbf{A}_n\mathbf{P}\mathbf{u}_n - \mathbf{D}_n\mathbf{v}_n
\bigr] + \mathcal{O}(\Delta\tau^3),
\label{eq:backward_init_correct}
\end{align}
where $\mathbf{v}_n$ denotes the initial velocity at $t_n$. Following \cite{GroteMitkova2013b}, we set
 $\mathbf{v}_n = \mathbf{u}'(t_n)$ and approximate it
to second-order accuracy by using $\mathbf{u}_n$ and $\mathbf{u}_{n-1}$ only. To do so, we write
\begin{align}
\mathbf{v}_n \approx \frac{\mathbf{v}_{n-1/2} + \mathbf{v}_{n+1/2}}{2},
\label{eq:vn_avg}
\end{align}
where $\mathbf{v}_{n-1/2}$ is approximated by a second-order centered finite-difference,
\begin{align}
\mathbf{v}_{n-1/2} = \frac{\mathbf{u}_n - \mathbf{u}_{n-1}}{\Delta t} 
+ \mathcal{O}(\Delta t^2),
\label{eq:vn_minus}
\end{align}
whereas $\mathbf{v}_{n+1/2}$ is obtained from the ODE \eqref{eq:ode_system} evaluated at $t_n$,
\begin{align}
\frac{\mathbf{v}_{n+1/2} - \mathbf{v}_{n-1/2}}{\Delta t} 
+ \mathbf{D}_n\mathbf{v}_n 
= -\mathbf{A}_n\mathbf{u}_n + \mathcal{O}(\Delta t^2),
\label{eq:vn_ode}
\end{align}
as $\mathbf{u}_{n+1}$ is still unknown.This gives
\begin{align}
\mathbf{v}_{n+1/2} = \left(\mathbf{I} + \frac{\Delta t}{2}\mathbf{D}_n\right)^{-1}
\left\{\left(\mathbf{I} - \frac{\Delta t}{2}\mathbf{D}_n\right)
\frac{\mathbf{u}_n - \mathbf{u}_{n-1}}{\Delta t}
- \Delta t\,\mathbf{A}_n\mathbf{u}_n\right\} 
+ \mathcal{O}(\Delta t^2).
\label{eq:vn_plus}
\end{align}
Inserting \eqref{eq:vn_minus} and \eqref{eq:vn_plus} into \eqref{eq:vn_avg} then
yields the second-order approximation
\begin{align}
\mathbf{v}_n = \frac{1}{2}\left[\frac{\mathbf{u}_n - \mathbf{u}_{n-1}}{\Delta t}
+ \left(\mathbf{I} + \frac{\Delta t}{2}\mathbf{D}_n\right)^{-1}
\left\{\left(\mathbf{I} - \frac{\Delta t}{2}\mathbf{D}_n\right)
\frac{\mathbf{u}_n - \mathbf{u}_{n-1}}{\Delta t}
- \Delta t\,\mathbf{A}_n\mathbf{u}_n\right\}\right]
+ \mathcal{O}(\Delta t^2).
\label{eq:vn_second_order}
\end{align}.
By using that approximation for $\mathbf{v}_n$ in \eqref{eq:forward_init_correct} and \eqref{eq:backward_init_correct}, we can thus compute both $\widetilde{\mathbf{u}}_1^+$ and $\widetilde{\mathbf{u}}_1^-$.

The subsequent $p-1$ leapfrog/Crank--Nicolson steps to numerically solve \eqref{eq:auxiliary_problem} 
on $[0,\Delta t]$ are straightforward:
\begin{align}
\bigl(\mathbf{I} + \tfrac{\Delta\tau}{2}\mathbf{D}_m\bigr)
\widetilde{\mathbf{u}}_{m+1}^+
&= \bigl(\mathbf{I} - \tfrac{\Delta\tau}{2}\mathbf{D}_m\bigr)
\widetilde{\mathbf{u}}_{m-1}^+
+ 2\widetilde{\mathbf{u}}_m^+
+ \Delta\tau^2\bigl[
\mathbf{w}_n - \mathbf{A}_m\mathbf{P}\widetilde{\mathbf{u}}_m^+
\bigr],
\label{eq:forward_rec_correct}
\end{align}
Similarly, the leapfrog/Crank--Nicolson discretization of \eqref{eq:backward_ode} 
on $[-\Delta t, 0]$ for $m = 1,\ldots,p-1$  reads:
\begin{align}
\bigl(\mathbf{I} - \tfrac{\Delta\tau}{2}\mathbf{D}_{-m}\bigr)
\widetilde{\mathbf{u}}_{m+1}^{-}
= \bigl(\mathbf{I} + \tfrac{\Delta\tau}{2}\mathbf{D}_{-m}\bigr)
\widetilde{\mathbf{u}}_{m-1}^{-}
+ 2\widetilde{\mathbf{u}}_{m}^{-}
+ \Delta\tau^2\bigl[
\mathbf{w}_n - \mathbf{A}_{-m}\mathbf{P}\widetilde{\mathbf{u}}_{m}^{-}
\bigr].
\label{eq:backward_rec_correct}
\end{align}
Note that all those $p-1$ additional steps only involve multiplications of $ \mathbf{A}_m$ or $ \mathbf{A}_{-m}$ with 
the restriction of $\widetilde{\mathbf{u}}_{m}^{\pm}$ to the 'fine' region. 


Once both $\widetilde{\mathbf{u}}_p^+$ and $\widetilde{\mathbf{u}}_p^-$ have been computed, 
we recover $\mathbf{u}_{n+1}$ from \eqref{eq:update_formula} as
\begin{align}
\bigl(\mathbf{I}+\tfrac{\Delta t}{2}\mathbf{D}_n\bigr)\mathbf{u}_{n+1}
&= \bigl(\mathbf{I}-\tfrac{\Delta t}{2}\mathbf{D}_n\bigr)\mathbf{u}_{n-1}
+ \widetilde{\mathbf{u}}_p^+ + \widetilde{\mathbf{u}}_p^-
+ \frac{\Delta t}{2}\mathbf{D}_n
\bigl[\widetilde{\mathbf{u}}_p^+ - \widetilde{\mathbf{u}}_p^-\bigr].
\label{eq:final_update_correct}
\end{align}

%
In summary, the second-order leapfrog/Crank-Nicolson based local time-stepping algorithm proceeds as follows: 
\begin{algorithm}[H]
\caption{Second-order LTS for
$\mathbf{u}''+\mathbf{D}(t)\mathbf{u}'+\mathbf{A}(t)\mathbf{u}=0$
(LF/CN-LTS)}
\label{alg:localTS}
\begin{algorithmic}[1]

\STATE Given $\mathbf{u}_{n-1}, \mathbf{u}_n$, set $t = t_n$,
$\mathbf{D}_n = \mathbf{D}(t_n)$, $\mathbf{A}_n = \mathbf{A}(t_n)$.

\STATE Compute
\begin{align*}
\mathbf{w}_n &:= -\mathbf{A}_n(\mathbf{I}-\mathbf{P})\mathbf{u}_n,
\end{align*}
and \begin{align*}
\mathbf{v}_n &:= \frac{1}{2}\left[
\frac{\mathbf{u}_n - \mathbf{u}_{n-1}}{\Delta t}
+ \bigl(\mathbf{I}+\tfrac{\Delta t}{2}\mathbf{D}_n\bigr)^{-1}
\left\{
\bigl(\mathbf{I}-\tfrac{\Delta t}{2}\mathbf{D}_n\bigr)
\frac{\mathbf{u}_n-\mathbf{u}_{n-1}}{\Delta t}
- \Delta t\,\mathbf{A}_n\mathbf{u}_n
\right\}
\right].
\end{align*}

\STATE Initialize each branch:
\begin{align*}
\widetilde{\mathbf{u}}_{0}^{+} = \widetilde{\mathbf{u}}_{0}^{-} &:= \mathbf{u}_n, \\
\widetilde{\mathbf{u}}_{1}^{+} &:= \mathbf{u}_n + \Delta\tau\,\mathbf{v}_n
+ \frac{\Delta\tau^2}{2}\bigl[
\mathbf{w}_n - \mathbf{A}_n\mathbf{P}\mathbf{u}_n - \mathbf{D}_n\mathbf{v}_n
\bigr], \\
\widetilde{\mathbf{u}}_{1}^{-} &:= \mathbf{u}_n - \Delta\tau\,\mathbf{v}_n
+ \frac{\Delta\tau^2}{2}\bigl[
\mathbf{w}_n - \mathbf{A}_n\mathbf{P}\mathbf{u}_n - \mathbf{D}_n\mathbf{v}_n
\bigr].
\end{align*}

\FOR{$m = 1$ \TO $p-1$}
\STATE Compute
$\mathbf{D}_m = \mathbf{D}(t_n + m\Delta\tau)$,
$\mathbf{A}_m = \mathbf{A}(t_n + m\Delta\tau)$,
$\mathbf{D}_{-m} = \mathbf{D}(t_n - m\Delta\tau)$,
and $\mathbf{A}_{-m} = \mathbf{A}(t_n - m\Delta\tau)$.
\STATE Solve for the forward branch:
\begin{align*}
\bigl(\mathbf{I} + \tfrac{\Delta\tau}{2}\mathbf{D}_m\bigr)
\widetilde{\mathbf{u}}_{m+1}^{+}
&= -\bigl(\mathbf{I} - \tfrac{\Delta\tau}{2}\mathbf{D}_m\bigr)
\widetilde{\mathbf{u}}_{m-1}^{+}
+ 2\widetilde{\mathbf{u}}_{m}^{+}
+ \Delta\tau^2\bigl[
\mathbf{w}_n - \mathbf{A}_m\mathbf{P}\widetilde{\mathbf{u}}_{m}^{+}
\bigr].
 \label{eq:lts_recurrence_fwd}
\end{align*}
\STATE Solve for the backward branch:
\begin{align*}
\bigl(\mathbf{I} - \tfrac{\Delta\tau}{2}\mathbf{D}_{-m}\bigr)
\widetilde{\mathbf{u}}_{m+1}^{-}
&= \bigl(\mathbf{I} + \tfrac{\Delta\tau}{2}\mathbf{D}_{-m}\bigr)
\widetilde{\mathbf{u}}_{m-1}^{-}
+ 2\widetilde{\mathbf{u}}_{m}^{-}
+ \Delta\tau^2\bigl[
\mathbf{w}_n - \mathbf{A}_{-m}\mathbf{P}\widetilde{\mathbf{u}}_{m}^{-}
\bigr].
\end{align*}
\ENDFOR

\STATE Compute
\begin{align*}
\mathbf{u}_{n+1}
&= \bigl(\mathbf{I}+\tfrac{\Delta t}{2}\mathbf{D}_n\bigr)^{-1}
\Bigl\{
-\bigl(\mathbf{I}-\tfrac{\Delta t}{2}\mathbf{D}_n\bigr)\mathbf{u}_{n-1}
+ \widetilde{\mathbf{u}}_{p}^{+} + \widetilde{\mathbf{u}}_{p}^{-}
+ \tfrac{\Delta t}{2}\mathbf{D}_n
\bigl[\widetilde{\mathbf{u}}_{p}^{+} - \widetilde{\mathbf{u}}_{p}^{-}\bigr]
\Bigr\}.
\end{align*}

\end{algorithmic}
\end{algorithm}

In Steps 6 and 7, the forward and backward branches involve the inversion of 
the diagonal matrices $\bigl(\mathbf{I} \pm \frac{\Delta\tau}{2}\mathbf{D}_{\pm m}\bigr)$. 
Although  $\mathbf{D}_{\pm m}$ is in general indefinite due to damping and driving, it is bounded and thus 
$\bigl(\mathbf{I} \pm \frac{\Delta\tau}{2}\mathbf{D}_{\pm m}\bigr)$ invertible for $\Delta \tau$ sufficiently small. 

For $p = 1$ or $\mathbf{P} = \mathbf{0}$, Algorithm~\ref{alg:localTS} reduces to the standard 
LF/CN method without local time-stepping.

\begin{rmk}
    In comparison to the standard single-step LF/CN method,
     the LF/CN-LTS Algorithm involves $p-1$ additional multiplications 
     with $ \mathbf{A}_m$ and $ \mathbf{A}_{-m}$ in Steps 6 and 7. 
     Since those matrix-vecor multiplications only apply to the restriction 
     $\mathbf{P}\widetilde{\mathbf{u}}_{m}^{\pm}$ to the 'fine' region of the numerical solution, 
     that extra computational work will be small whenever the number of dof's
    inside the refined region is small compared to the total number of dof's. 
    Moreover, all matrix inversions or linear systems involving 
    $\mathbf{I} \pm \frac{\Delta t}{2}\mathbf{D}_{\pm m}$ are trivial 
    as $\mathbf{D}_{\pm m}$ is assumed diagonal via mass-lumping. 
    In that sense the LF/CN-LTS Algorithm
    is a fully explicit local time-stepping method. 
     \end{rmk}


%

\section{Numerical experiments}
\label{sec:numexp}
Here we present a series of numerical experiments to assess the accuracy and performance of the finite element approximation of the wave equation with time-dependent coefficients when combined with leapfrog/Crank-Nicolson (LF/CN) time integration. First, we apply the LF/CN Galerkin method to the wave equation with time-dependent 
coefficients to corroborate the optimal convergence rates established in Theorem \ref{thm:fullydisc}. 
Second, we apply the LF/CN-LTS($p$) local time-stepping algorithm from Section 5, which takes $p$ local time-steps of size $\Delta \tau = \Delta t / p$ for each global time-step $\Delta t$, to a situation of local mesh refinement. Our numerical results
demonstrate that the LF/CN-LTS($p$) method also achieves second-order optimal convergence under a CFL
stability condition independent of the rate of local refinement $p$. Finally, we apply
the LF/CN-LTS($p$) algorithm to a time-modulated discontinuous metamaterial in two space dimensions
with complex geometry and local mesh refinement to illustrate its usefulness and versatility. 
%

\subsection{Convergence of the leapfrog/Crank--Nicolson method}
\label{sec:num_exp1}

We consider the second-order wave equation on the interval $\Omega = (0,1)$,
\[
\frac{1}{\kappa(x,t)}\,\frac{\partial^2 u}{\partial t^2} 
+ \sigma(x,t)\,\frac{\partial u}{\partial t}  
- \frac{\partial} {\partial x}\!\left(\frac{1}{\rho(x,t)}\,\frac{\partial u}{\partial x}\right) = 0,
\]
subject to homogeneous Dirichlet boundary 
conditions. The coefficient $\sigma(x,t)$ either acts as a gain when 
negative (adding energy) or as a loss when positive (removing energy), thus actively coupling
the medium to the wave dynamics. The material coefficients of the time-varying medium are
\[
    \frac{1}{\rho(x,t)} = 1 + \beta_\rho\,f(x)g(t),
    \qquad
    \frac{1}{\kappa(x,t)} = 1 + \beta_\rho\,f(x)g(t),
    \qquad
    \sigma(x,t) = \beta_\sigma\,f(x)\tilde{g}(t),
\]
with the spatial modulation governed by a Gaussian centered at $x_0 = 0.5$ of
width $\delta = 0.2$,
\begin{equation*}
    f(x) = \frac{1}{2}\,e^{-((x-0.5)/0.2)^2}, \qquad 
    g(t) = \sin(2\pi t), \qquad 
    \tilde{g}(t) = 2\pi\cos(2\pi t),
\end{equation*}
and modulation amplitudes $\beta_\rho = 0.2$ and $\beta_\sigma = 0.3$.
Due to the separable form of the material parameters chosen here for simplicity, 
the time-dependent mass, stiffness and damping matrices can be expressed as preassembled linear combinations,
\begin{equation}
    \mathbf{M}(t) = \mathbf{M}_1 + \beta_\rho\, g(t)\,\mathbf{M}_2, \qquad
    \mathbf{K}(t) = \mathbf{K}_1 + 2g(t)\,\mathbf{K}_2 + g(t)^2\,\mathbf{K}_3, \qquad
    \mathbf{\Sigma}(t) = \beta_\sigma\,\tilde{g}(t)\,\mathbf{\Sigma},
    \label{eq:matrices_sep}
\end{equation}
thereby avoiding the need for repeated matrix reassembly at every time-step.

The initial condition corresponds to a Gaussian pulse
\begin{equation}
    u(x,0) = \exp\!\left(-\frac{(x - x_0)^2}{\delta^2}\right),
    \qquad x_0 = 0.5,\quad \delta = 0.1,
\end{equation}
traveling at unit speed across $\Omega$, with the initial velocity set to 
enforce rightward propagation in the unmodulated (static) background medium.

\begin{figure}[t]
\centering
\includegraphics[width=0.65\textwidth]{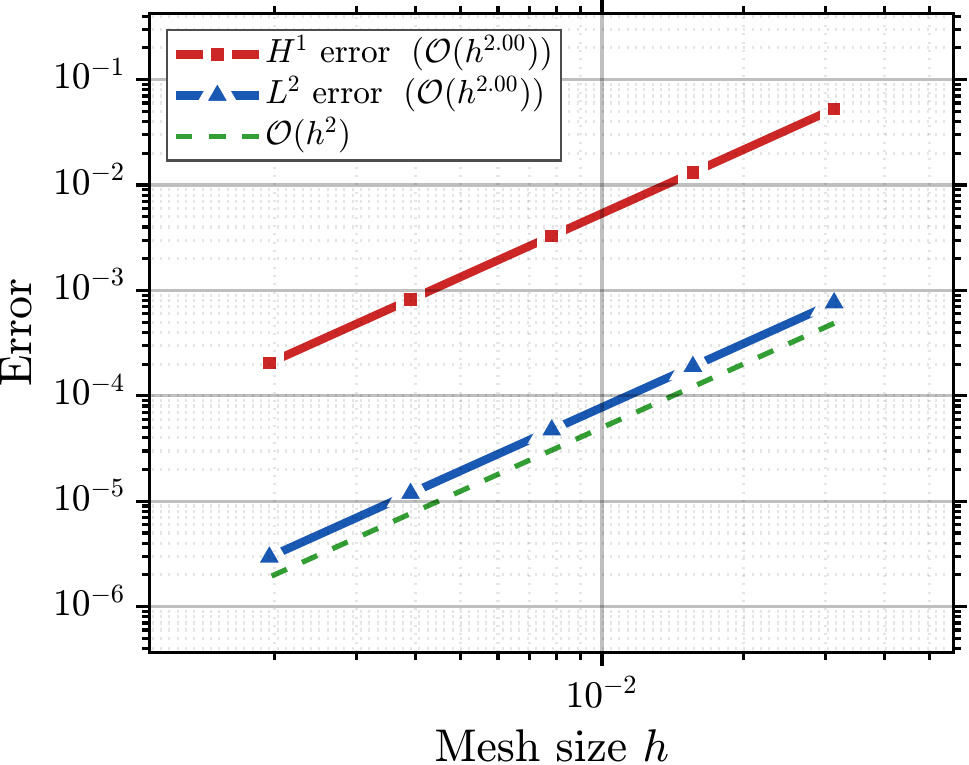}
\caption{Leapfrog/Crank--Nicolson scheme. $L^2$ and $H^1$ errors vs. mesh 
size $h$ for $\mathcal{P}_2$-FEM.}
\label{fig:convergence_lfcn}
\end{figure}

For the space discretization we use standard, continuous $\mathcal{P}_2$-FE on a sequence of 
uniform meshes of size $h = 1/N$ for $N = 32, 64, 128, 256, 512$. 
For the time discretization we use the LF/CN method
with time-step $\Delta t = \mathrm{CFL}\cdot h$ and
$\mathrm{CFL} = 0.3$. Since no closed-form exact solution is 
available for the variable-coefficient problem, the numerical errors are calculated
against a reference solution computed on a 16 times finer uniform mesh.
%
The first step $u^h(\cdot,\Delta t)$ is obtained from 
a second-order Taylor expansion using the initial displacement and velocity. 

In Figure~\ref{fig:convergence_lfcn}, we monitor the $L^2$ and $H^1$ errors at the final time $T = 0.1$ as
the mesh size $h$ is systematically reduced. Even in the presence of 
time-varying coefficients, we observe
second-order convergence both in the $L^2$-norm and in the 
$H^1$-norm, as expected for $\mathcal{P}_2$ finite elements combined 
with the second-order LF/CN time integrator,

\subsection{Convergence of LTS-LF/CN($p$) method}
\label{sec:num_exp2}

Next, we assess the performance of the fully explicit LF/CN local time-stepping (LTS-LF/CN($p$) )method 
 from Section 5, which takes $p$ local time-steps of size $\Delta \tau = \Delta t / p$ for each global time-step $\Delta t$
 inside the region of local mesh refinement. In doing so, 
 we consider the same wave equation and boundary conditions as in Section~\ref{sec:num_exp1}.
We also use the identical  $\mathcal{P}_2$-FE discretization in space and CFL stability limit
on the time-step, $\Delta t = \mathrm{CFL}\cdot H_{\mathrm{coarse}}$, $\mathrm{CFL} = 0.3$,
but now partition the computational domain, $\Omega = (0,1)$, into three 
subregions as illustrated in Fig.~\ref{fig:mesh_lts}. The two outer 
intervals $[0, 0.4]$ and $[0.6, 1]$ are discretized with a coarse mesh of 
size $H_{\mathrm{coarse}} = 1/N$ for $N = 32, 64, 128, 256$, while the 
inner interval $[0.4, 0.6]$ where the space-time modulation $f(x)g(t)$ 
is concentrated, is discretized with a finer mesh of size
\begin{equation}
    h_{\mathrm{fine}} = \frac{H_{\mathrm{coarse}}}{p}.
\end{equation}
Hence, as the mesh is locally refined with coarse-to-fine mesh size ratio $p \geq 1$,
the LTS-LF/CN($p$) 
scheme takes $p$ local sub-steps of size $\Delta\tau = \Delta t/p$ inside the 
fine region, while the global time-step $\Delta t$ remains identical inside the coarse region.

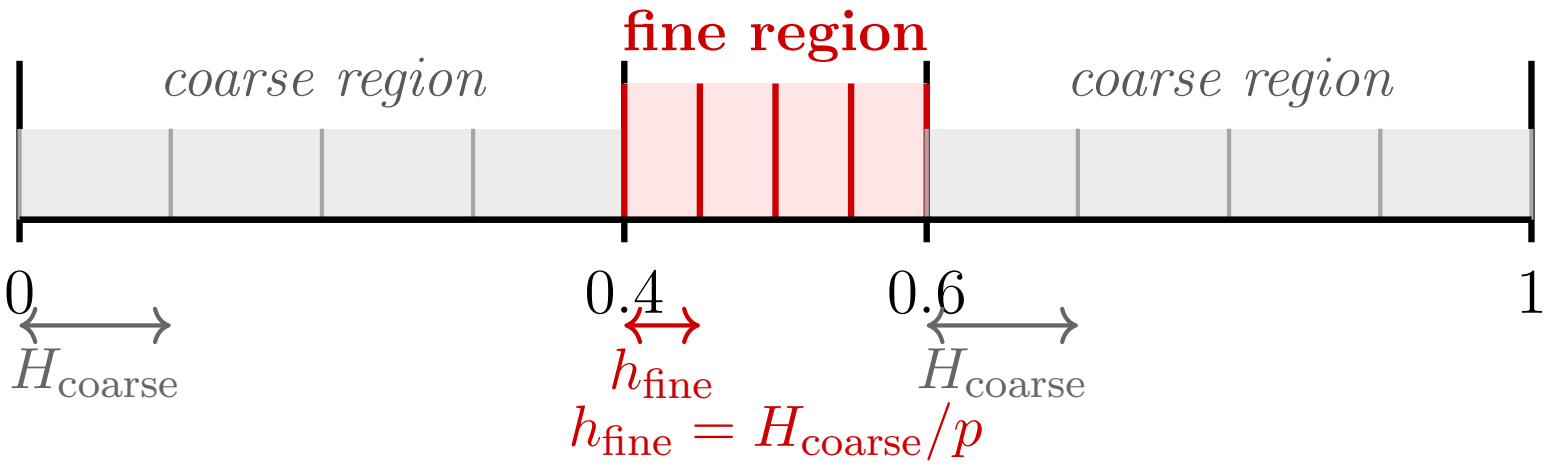
\begin{figure}[h!]
\centering
\begin{tikzpicture}[scale=1.0]

    \def\L{10}
    \def\La{4}
    \def\Lb{2}
    \def\Lc{4}
    \def\H{0.6}
    \def\Hf{0.9}
    \def\dy{-1.6}

    \def\hc{1}
    \foreach \x in {0,1,...,4}{
        \draw[gray!60, thick] (\x, 0) -- (\x, \H);
    }

    \def\hf{0.5}
    \foreach \x in {4, 4.5, 5, 5.5, 6}{
        \draw[red!80!black, very thick] (\x, 0) -- (\x, \Hf);
    }

    \foreach \x in {6,7,...,10}{
        \draw[gray!60, thick] (\x, 0) -- (\x, \H);
    }

    \draw[black, very thick] (0,0) -- (\L,0);

    \draw[black, very thick] (0, -0.15) -- (0, \Hf+0.15);
    \draw[black, very thick] (\L, -0.15) -- (\L, \Hf+0.15);
    \draw[black, very thick] (\La, -0.15) -- (\La, \Hf+0.15);
    \draw[black, very thick] (\La+\Lb, -0.15) -- (\La+\Lb, \Hf+0.15);

    \node[below] at (0,    -0.2) {$0$};
    \node[below] at (\La,  -0.2) {$0.4$};
    \node[below] at (\La+\Lb, -0.2) {$0.6$};
    \node[below] at (\L,   -0.2) {$1$};

    \fill[gray!15]  (0,0)       rectangle (\La, \H);
    \fill[red!10]   (\La,0)     rectangle (\La+\Lb, \Hf);
    \fill[gray!15]  (\La+\Lb,0) rectangle (\L, \H);

    \foreach \x in {0,1,...,4}{
        \draw[gray!70, thick] (\x, 0) -- (\x, \H);
    }
    \foreach \x in {4, 4.5, 5, 5.5, 6}{
        \draw[red!80!black, very thick] (\x, 0) -- (\x, \Hf);
    }
    \foreach \x in {6,7,...,10}{
        \draw[gray!70, thick] (\x, 0) -- (\x, \H);
    }
    \draw[black, very thick] (0,0) -- (\L,0);

    \draw[<->, thick, gray!80!black] 
        (0, -0.7) -- (1, -0.7) 
        node[midway, below, font=\small] {$H_{\mathrm{coarse}}$};
    \draw[<->, thick, red!80!black] 
        (4, -0.7) -- (4.5, -0.7) 
        node[midway, below, font=\small] {$h_{\mathrm{fine}}$};
    \draw[<->, thick, gray!80!black] 
        (6, -0.7) -- (7, -0.7) 
        node[midway, below, font=\small] {$H_{\mathrm{coarse}}$};

    \node[above, gray!70!black, font=\small\itshape] 
        at (2, \H) {coarse region};
    \node[above, red!80!black, font=\small\bfseries, align=center] 
        at (5, \Hf) {fine region};
    \node[above, gray!70!black, font=\small\itshape] 
        at (8, \H) {coarse region};

    \node[red!80!black, font=\small] at (5, -1.4) 
        {$h_{\mathrm{fine}} = H_{\mathrm{coarse}}/p$};

\end{tikzpicture}
\caption{Computational mesh for the LTS-LF/CN($p$) convergence study on 
$\Omega=(0,1)$. The coarse regions $[0,0.4]$ and $[0.6,1]$ use mesh size 
$H_{\mathrm{coarse}}$, while the refined region $[0.4,0.6]$ uses the finer mesh size 
$h_{\mathrm{fine}} = H_{\mathrm{coarse}}/p$.}
\label{fig:mesh_lts}
\end{figure}

Here we set the material coefficients to
\[
    \frac{1}{\rho(x,t)}  = 1 + \beta_\rho\,f(x)g(t),
    \qquad
     \frac{1}{\kappa(x,t)}  = 1 + \beta_\kappa\,f(x)g(t),
    \qquad
    \sigma(x,t) = \beta_\sigma\,f(x)\tilde{g}(t),
\]
again with the spatial modulation governed by a Gaussian centered at $x_r = 0.5$ of
width $\sigma_r = 0.2$,
\[
    f(x) = \tfrac{1}{2}\exp\!\left(-\frac{(x-x_r)^2}{2\sigma_r^2}\right),  \qquad g(t) = \cos(2\pi t), \qquad \tilde{g}(t) = -2\pi\sin(2\pi t),
\]
and time-modulation amplitudes $\beta_\rho = 0.2$, $\beta_\kappa = 0.4$, and 
$\beta_\sigma = 0.3$. As in~\eqref{eq:matrices_sep}, the separable 
structure again allows the time-dependent matrices to be expressed as 
preassembled linear combinations with no repeated reassembly at every time-step.
The initial condition corresponds to a right-travelling Gaussian pulse centered at 
$x_0 = 0.1$ of width $\delta = 0.1$, with the initial velocity set to 
enforce rightward propagation in the unmodulated medium. 

At each global time level $t_n$, the LTS-LF/CN($p$) scheme advances the 
solution as described in Section 5. The coarse 
contribution $\mathbf{w}_n = -\mathbf{A}_n(\mathbf{I}-\mathbf{P})\mathbf{u}_n$ 
is frozen at $t_n$ and used as a constant forcing throughout the $p$ inner 
sub-steps, where $\mathbf{P}$ is the diagonal projection onto the fine-region 
degrees of freedom. The two auxiliary branches 
$\widetilde{\mathbf{u}}_m^+$ and $\widetilde{\mathbf{u}}_m^-$, 
initialized in \eqref{eq:forward_init_correct}--\eqref{eq:backward_init_correct} 
using the second-order velocity estimate 
\eqref{eq:vn_second_order} in Steps 2 and 3 of the algorithm,
are advanced separately by the leapfrog/Crank--Nicolson recurrences in Steps 6 and 7, 
with the 
forward branch using coefficients at $t_n + m\Delta\tau$ and the backward 
branch using coefficients at $t_n - m\Delta\tau$. The global update then 
follows from Step 9 of the LF/CN-LTS($p$) algorithm. 

\begin{figure}[t]
\centering
\begin{tabular}{cc}
\includegraphics[width=0.48\textwidth]{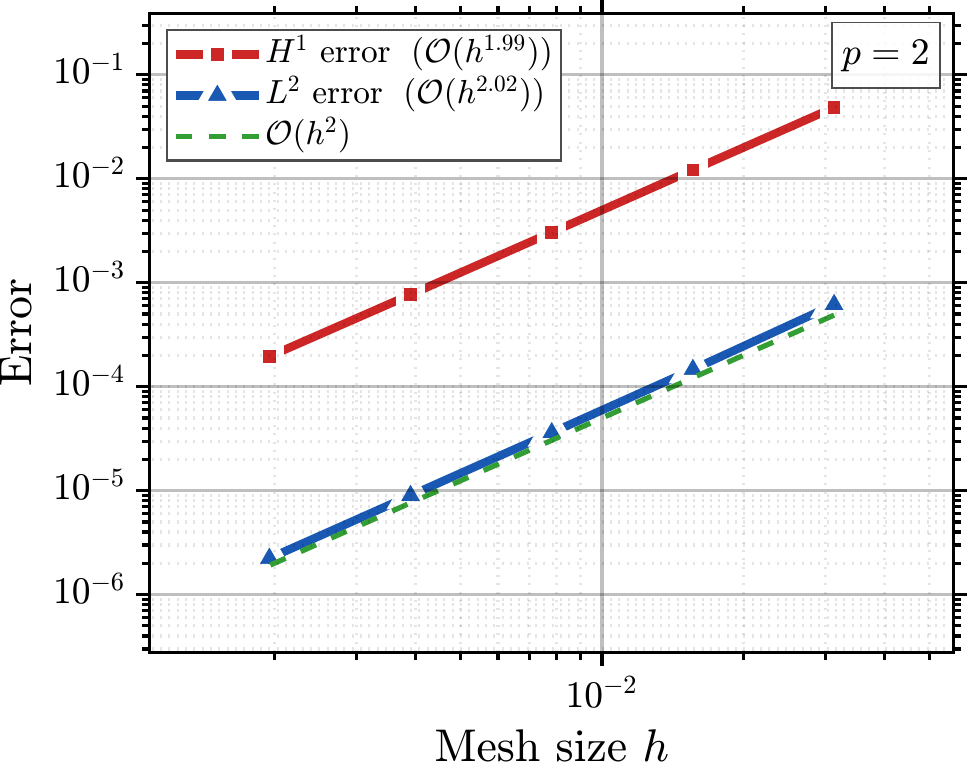} &
\includegraphics[width=0.48\textwidth]{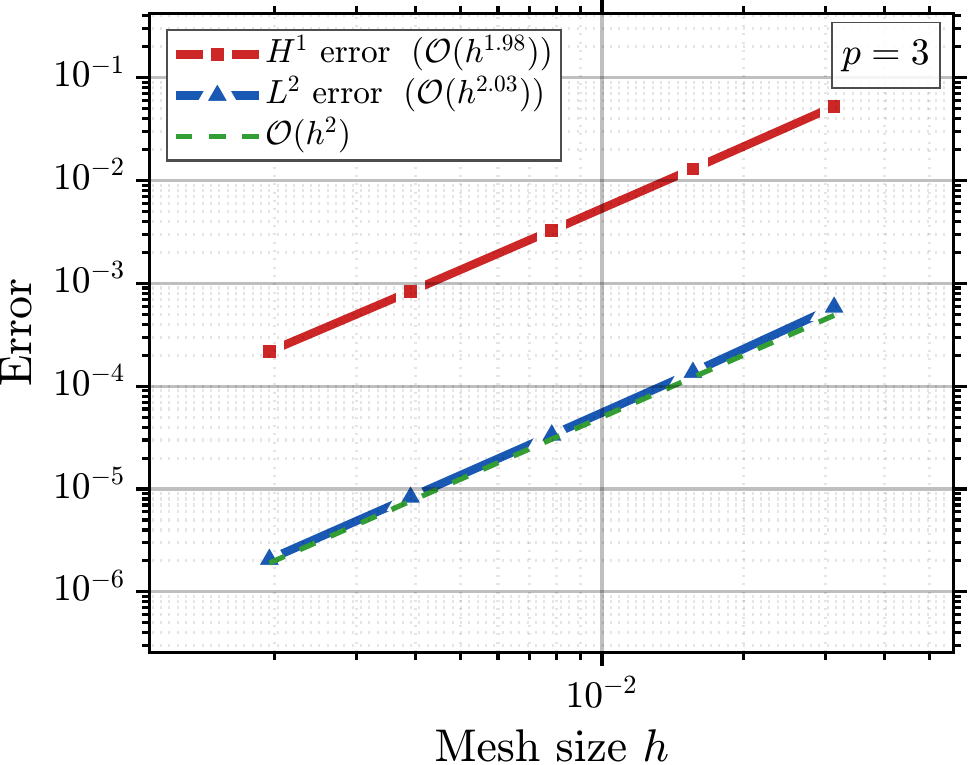} \\[6pt]
\includegraphics[width=0.48\textwidth]{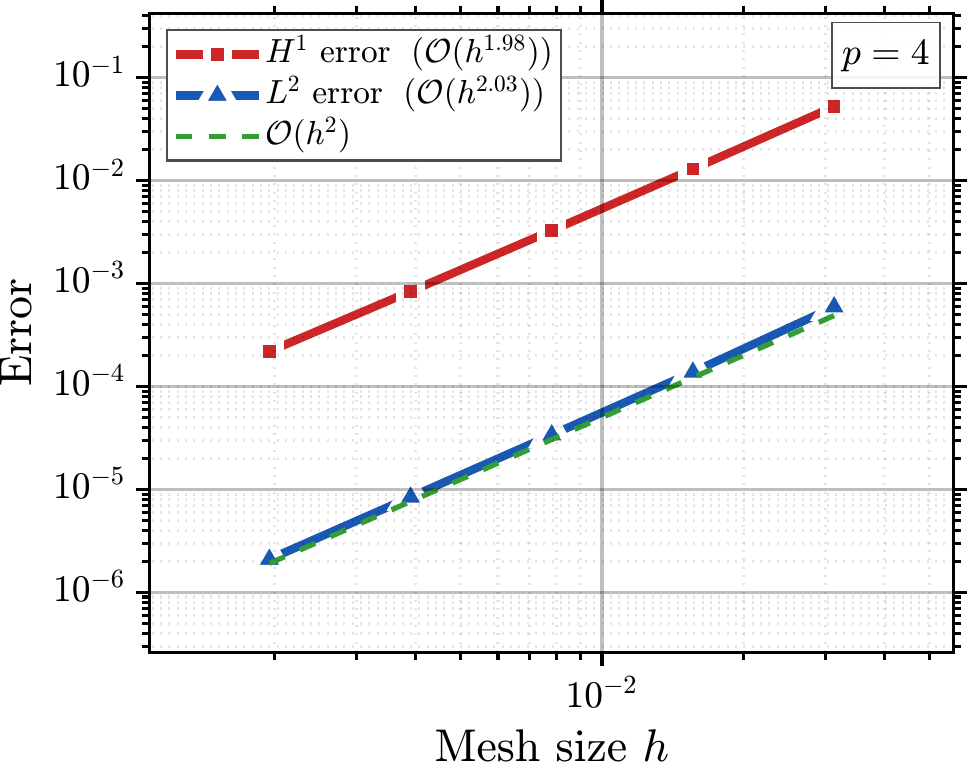} &
\includegraphics[width=0.48\textwidth]{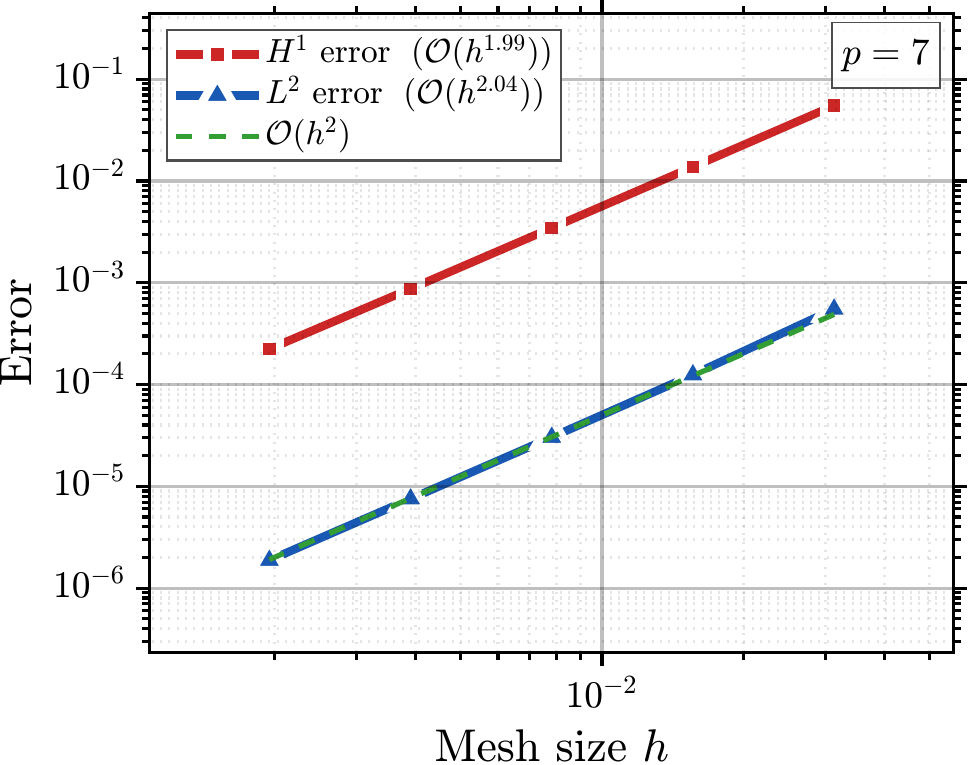}
\end{tabular}
\caption{LTS-LF/CN($p$) error versus $h=H_{\mathrm{coarse}}$ for
$\mathcal{P}_2$ finite elements and $p = 1, 2, 3, 7$ local sub-steps.
Second-order convergence in both $H^1$ and $L^2$ is observed in all cases,
confirming that the local time-stepping introduces no additional error 
beyond the underlying global scheme.}
\label{fig:convergence_lts_p}
\end{figure}

Figure~\ref{fig:convergence_lts_p} displays the $L^2$ and $H^1$ errors  at the final time $T = 0.1$
versus $h=H_{\mathrm{coarse}}$ for $p = 2, 3, 4, 7$, computed against
a reference solution on a 16 times finer uniform mesh using the standard 
LF/CN scheme without any local time-stepping. In every case the 
LTS-LF/CN($p$) scheme attains second-order convergence in both $H^1$ and 
$L^2$, independently of $p$. Moreover, the convergence rates are
indistinguishable across all values of $p$, confirming that the local 
time-stepping strategy introduces no additional error beyond that of the 
underlying global scheme, while permitting a $p$-fold increase in the 
admissible time-step size inside the coarse region.

\begin{rmk}
We have obtained similar results for other values of 
$p$, $\beta_\rho$, $\beta_\kappa$, and $\beta_\sigma$. In all cases, the 
LTS-LF/CN($p$) scheme achieves optimal second-order convergence both in the $L^2$ and 
the $H^1$ norm, independently of the number of local time-steps $p$ or the 
modulation amplitudes. The LF/CN-LTS($p$) algorithm derived in Section 5 thus preserves the full 
accuracy of the underlying leapfrog/Crank--Nicolson scheme while permitting 
a $p$ times larger time-step inside the coarse region.
\end{rmk}

\subsection{Local time stepping for actively time-modulated resonators}

\begin{figure}[htbp]
    \centering
    \includegraphics[width=0.8\textwidth]{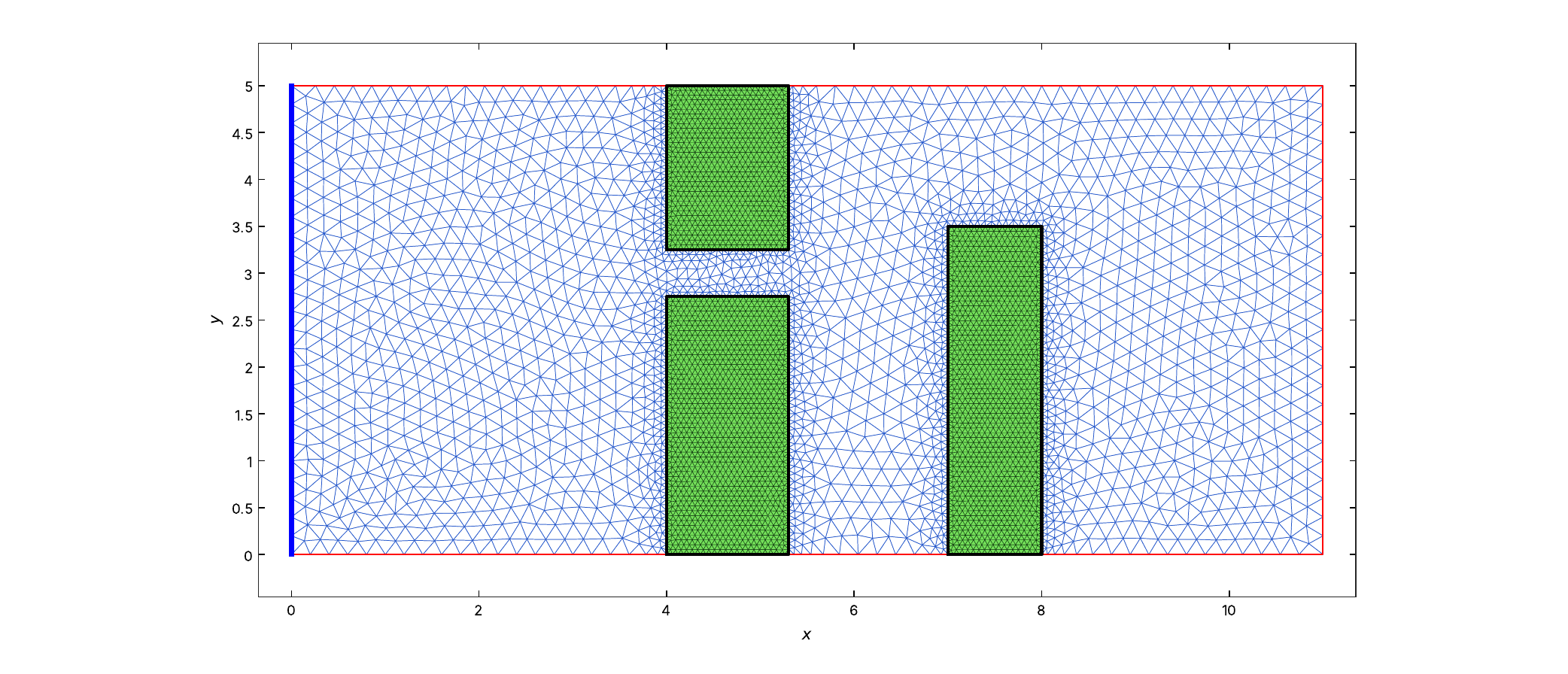}
   \caption{Triangulation of the domain.}
    \label{diamond_reso}
\end{figure}
We consider the two-dimensional acoustic wave equation \eqref{eq:wave} with
time-dependent coefficients $\rho(\mathbf{x},t)$ and $\kappa(\mathbf{x},t)$,
in the absence of damping. The computational domain
$\Omega = [0,11]\times[0,5]$ consists of a homogeneous background medium with
constant material properties $\rho_0 = \kappa_0 = 1$ and three rectangular
high-contrast resonators(green): two vertical slabs occupying
$[4,\,5.3]\times[0,\,2.75]$ and $[4,\,5.3]\times[3.25,\,5]$, separated by a
narrow slit $[4,\,5.3]\times[2.75,\,3.25]$ of background material, and a third
resonator $[7,\,8]\times[0,\,3.5]$ placed further downstream. In contrast to
the static configuration above, the resonators are here \emph{time-modulated}:
inside each resonator both material parameters follow
\[
\rho(\mathbf{x},t) \;=\; \kappa(\mathbf{x},t)
\;=\; \frac{0.1}{1 + 0.2\cos(\omega t)}, \qquad \omega = 2\pi,
\]
so that the coefficients oscillate periodically between $0.083$ and $0.125$
around the mean value $0.1$, yielding a persistent impedance contrast of
roughly one order of magnitude with respect to the background. The wave is
generated through an inhomogeneous Neumann condition on the left boundary,
\[
\frac{\partial u}{\partial n}\Big|_{x=0}
 \;=\; A\,\sin\!\big(\tfrac{\pi y}{L_y}\big)\cos(\omega_s t),
\qquad \omega_s = 2\pi,\; A = 1,
\]
while homogeneous Dirichlet conditions are imposed on the three remaining
boundaries.

Spatial discretization is performed using continuous piecewise linear
($\mathcal{P}_1$) finite elements on a locally refined triangulation of
$\Omega$ generated with the \textsc{Matlab} PDE Toolbox. The geometry is
described via constructive solid geometry (\texttt{decsg}) and meshed with
\texttt{generateMesh}, prescribing a per-face target mesh size
(\texttt{Hface}) of $h_{\mathrm{res}} = 0.012$ inside the resonators and
$h_{\mathrm{bg}} = 0.04$ in the background, with mesh gradation rate
$1.4$; this corresponds to approximately $80$ and $25$ elements per
wavelength, respectively, at the source frequency. Time integration uses the 
LTS-LF/CN scheme.
\begin{figure}[htbp]
    \centering
    \begin{subfigure}[b]{0.48\textwidth}
        \centering
        \includegraphics[width=\textwidth]{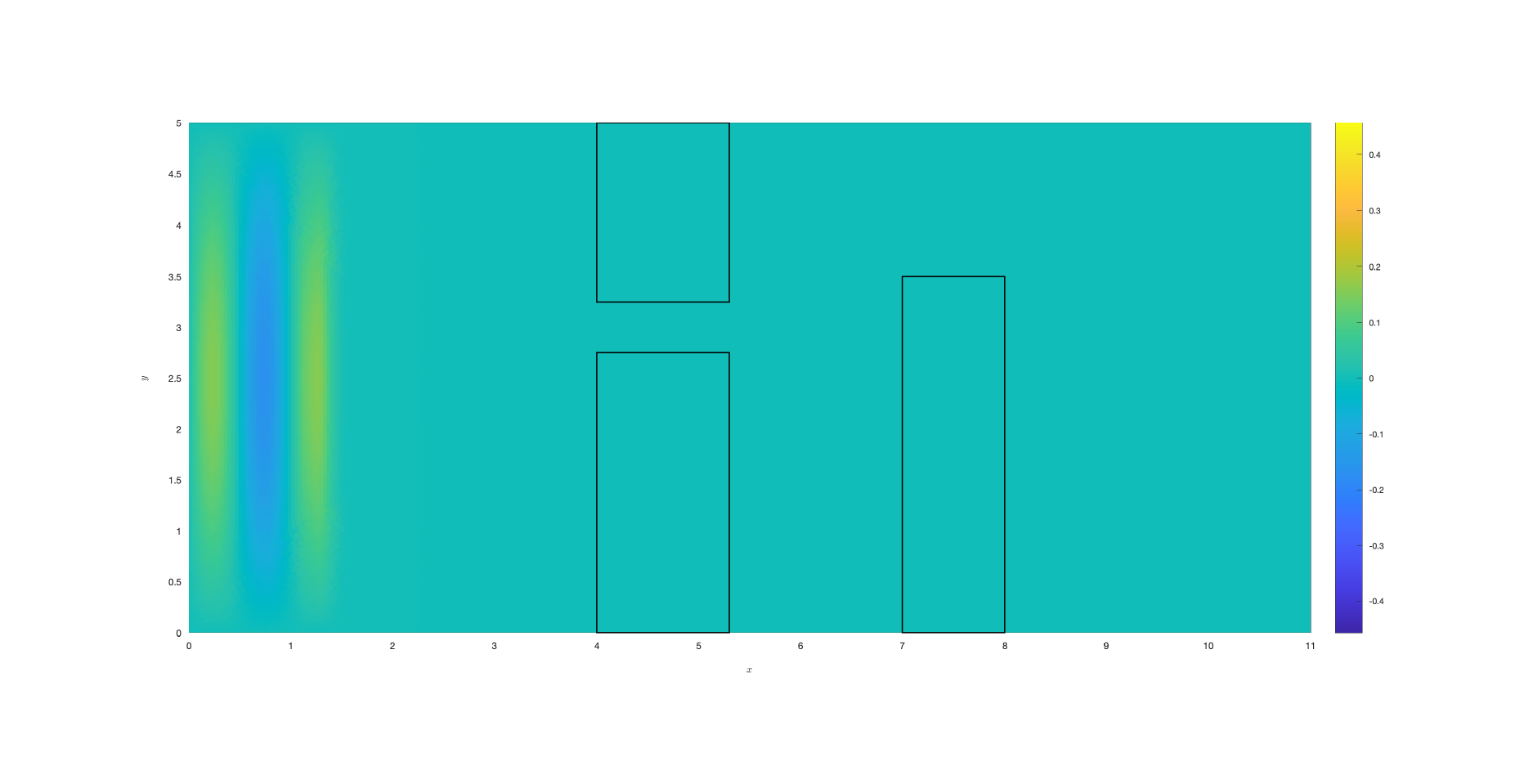}
        \caption{$t = 1.5$}
        \label{fig:snap1}
    \end{subfigure}
    \hfill
    \begin{subfigure}[b]{0.48\textwidth}
        \centering
        \includegraphics[width=\textwidth]{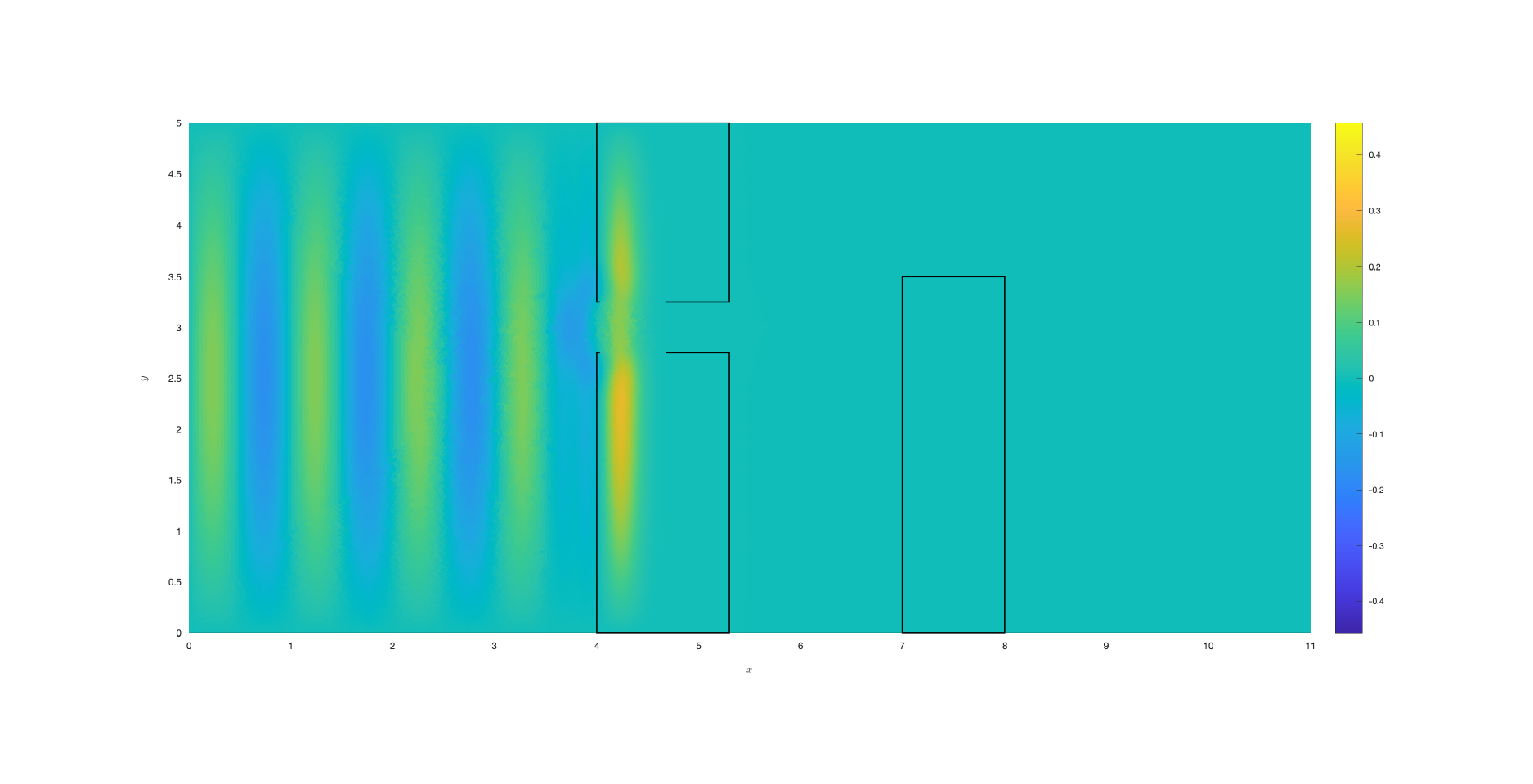}
        \caption{$t = 4.5$}
        \label{fig:snap2}
    \end{subfigure}

    \vspace{0.4em}

    \begin{subfigure}[b]{0.48\textwidth}
        \centering
        \includegraphics[width=\textwidth]{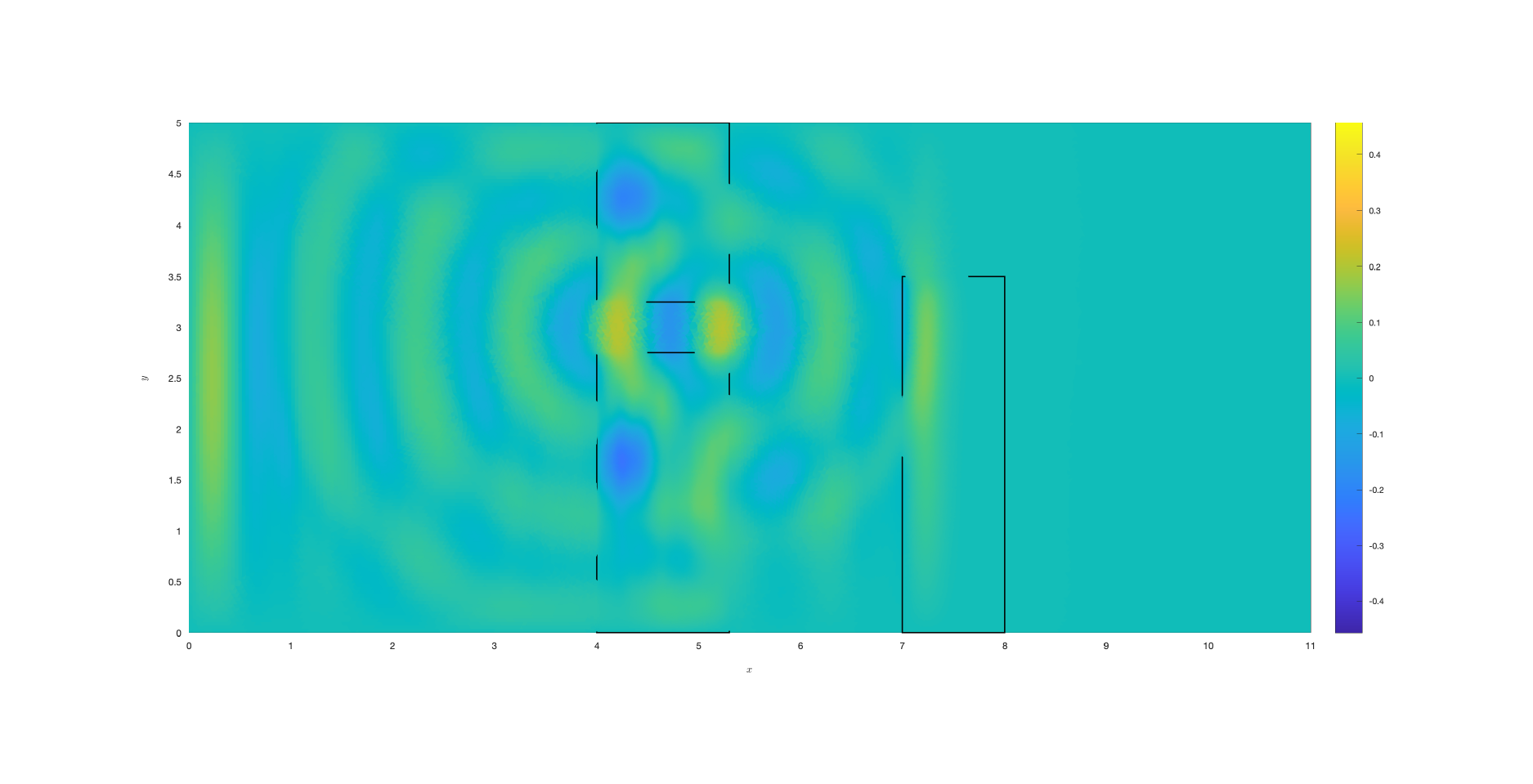}
        \caption{$t = 7.5$}
        \label{fig:snap3}
    \end{subfigure}
    \hfill
    \begin{subfigure}[b]{0.48\textwidth}
        \centering
        \includegraphics[width=\textwidth]{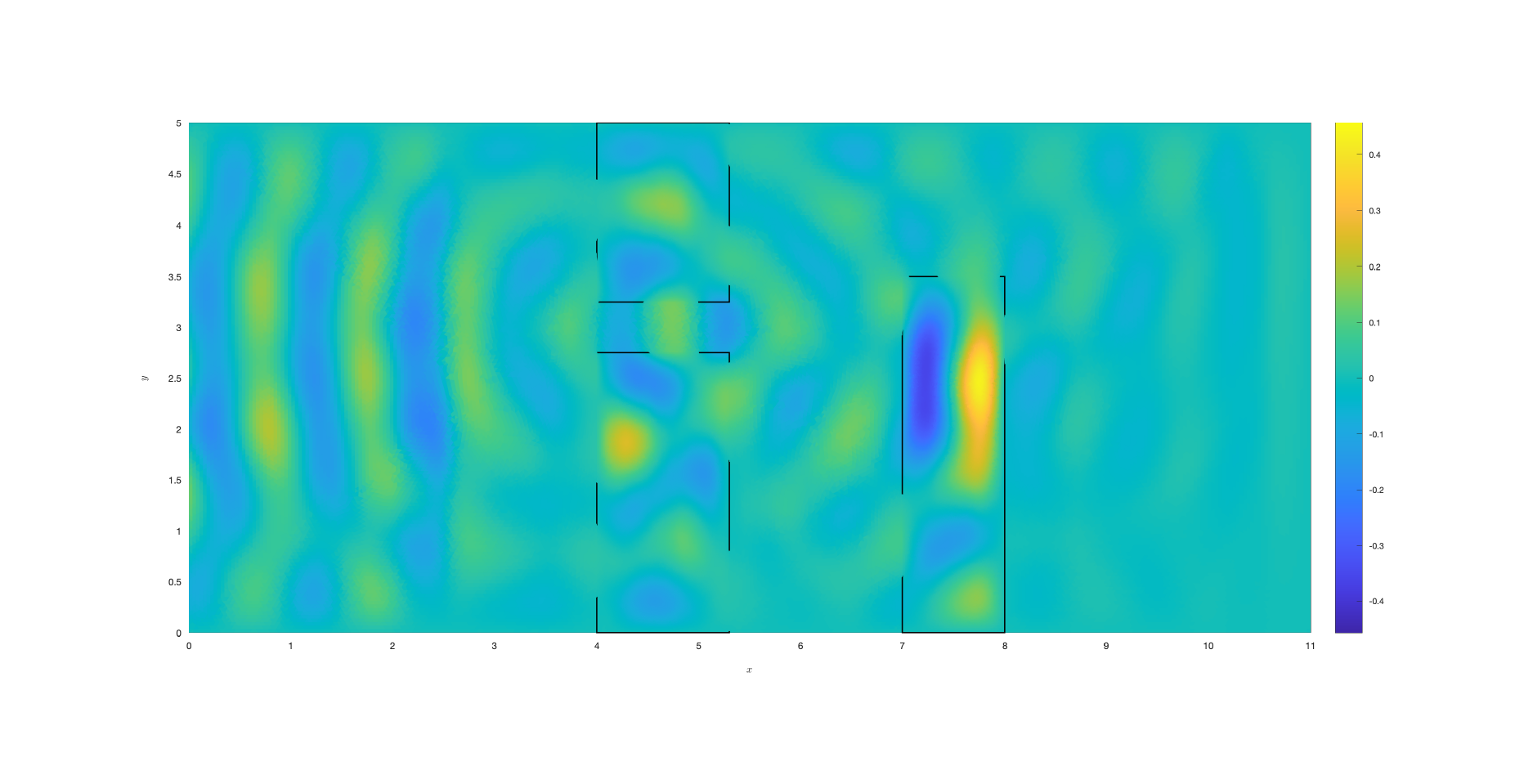}
        \caption{$t = 11.0$}
        \label{fig:snap4}
    \end{subfigure}
    \caption{Snapshots of the wave field propagating through the three
             time-modulated resonators: the incident wave (a) before reaching
             the double resonator, (b) diffracting through the slit,
             (c) interacting with the right resonator, and (d) the scattered
             field at late time.}
    \label{fig:wave_snapshots}
\end{figure}

\begin{appendix}
\section{Proof of Lemma \ref{lem:adapted_lemma4}}

\begin{proof}

Starting from the identity
\begin{align}
\mathbf{u}(t+\Delta t)-2\mathbf{u}(t)+\mathbf{u}(t-\Delta t)
= \Delta t^2\int_{-1}^{1}(1-|\theta|)\,\mathbf{u}''(t+\theta\Delta t)\,d\theta,
\label{eq:second_diff_integral}
\end{align}
which holds for any $C^2$ function,  
we first use the differential equation, $\mathbf{u}'' = -\mathbf{A}(t)\mathbf{u} - \mathbf{D}(t)\mathbf{u}'$ in \eqref{eq:second_diff_integral} satisfied by $\mathbf{u}$ to obtain
\begin{align}
\mathbf{u}(t+\Delta t)-2\mathbf{u}(t)+\mathbf{u}(t-\Delta t)
&= -\Delta t^2\int_{-1}^{1}(1-|\theta|)\Bigl[\mathbf{A}(t+\theta\Delta t)\mathbf{u}(t+\theta\Delta t) \nonumber \\
&\qquad + \mathbf{D}(t+\theta\Delta t)\mathbf{u}'(t+\theta\Delta t)\Bigr]d\theta.
\label{eq:substituted_integral}
\end{align}

Denote the second integral in \eqref{eq:substituted_integral} by
\begin{align}
I_{\mathrm{D}} := \Delta t^2\int_{-1}^{1}(1-|\theta|)\,\mathbf{D}(t+\theta\Delta t)\mathbf{u}'(t+\theta\Delta t)\,d\theta,
\label{eq:damping_integral}
\end{align}
or equivalently after the 
change of variable $s = t+\theta\Delta t$,
\begin{align}
I_{\mathrm{D}} = \Delta t\int_{t-\Delta t}^{\,t+\Delta t}
\Bigl(1-\frac{|s-t|}{\Delta t}\Bigr)\,\mathbf{D}(s)\mathbf{u}'(s)\,ds.
\label{eq:damping_integral_transformed}
\end{align}

With $U(s) := \mathbf{D}(s)\mathbf{u}(s)$
so that
\begin{align}
\mathbf{D}(s)\mathbf{u}'(s) = U'(s) - \mathbf{D}'(s)\mathbf{u}(s),
\label{eq:Dprime_expansion}
\end{align}
we then insert \eqref{eq:Dprime_expansion} into \eqref{eq:damping_integral_transformed} which yields
\begin{equation}
\label{eq:damping_split}
I_{\mathrm{D}} = \Delta t\int_{t-\Delta t}^{t+\Delta t}
\phi(s) U'(s)\,ds - \Delta t\int_{t-\Delta t}^{t+\Delta t}
\phi(s)\mathbf{D}'(s)\mathbf{u}(s)\,ds,
\end{equation}
where  $\phi(s):=1-|s-t|/\Delta t$.
We now denote the two integrals in \eqref{eq:damping_split} by $J_1$ and $J_2$, respectively. 

For $J_1$, we obtain from integration by parts:
\begin{equation}
J_1 = \int_{t-\Delta t}^{t+\Delta t} \phi(s) U'(s)\, ds
= \phi(s)U(s)\Big|_{t-\Delta t}^{t+\Delta t}
- \int_{t-\Delta t}^{t+\Delta t} \phi'(s) U(s)\,ds,
\label{eq:J1_by_parts}
\end{equation}
where 
\begin{align}
\phi'(s) =
\begin{cases}
 \displaystyle \frac{1}{\Delta t}, & s<t, \\[6pt]
\displaystyle -\frac{1}{\Delta t}, & s>t.
\end{cases}
\label{eq:phi_derivative}
\end{align}
Since $\phi(t\pm\Delta t)=0$, the boundary term in \eqref{eq:J1_by_parts} vanishes and therefore
\begin{align}
J_1 
= -\frac{1}{\Delta t}\int_{t-\Delta t}^{t} U(s)\,ds
  + \frac{1}{\Delta t}\int_{t}^{t+\Delta t} U(s)\,ds.
\label{eq:J1_evaluated}
\end{align}
Hence we have shown that 
\begin{equation}
\Delta t\,J_1
= \int_{t}^{t+\Delta t}\mathbf{D}(s)\mathbf{u}(s)\,ds
  - \int_{t-\Delta t}^{t}\mathbf{D}(s)\mathbf{u}(s)\,ds.
\label{eq:Delta_t_J1}
\end{equation}

For $J_2$, we easily show by Taylor expansion of $\mathbf{D}'(s)\mathbf{u}(s)$ and the symmetry of
$\phi(s)$ about $s=t$, together with $\int_{t-\Delta t}^{t+\Delta t}\phi(s)\,ds = \Delta t$, that
\begin{align}
J_2 = \int_{t-\Delta t}^{t+\Delta t} \phi(s)\,\mathbf{D}'(s)\mathbf{u}(s)\,ds
    = \Delta t\,\mathbf{D}'(t)\mathbf{u}(t) + \mathcal{O}(\Delta t^3).
\label{eq:J2_evaluated}
\end{align}
Hence we have shown that 
\begin{align}
-\Delta t\,J_2 = -(\Delta t)^2\,\mathbf{D}'(t)\mathbf{u}(t) + \mathcal{O}(\Delta t^4).
\label{eq:minus_Delta_t_J2}
\end{align}
By combining  \eqref{eq:Delta_t_J1} and \eqref{eq:minus_Delta_t_J2} in \eqref{eq:damping_split}, we thus obtain
\begin{equation}
I_{\mathrm{D}} = \int_{t}^{t+\Delta t}\mathbf{D}(s)\mathbf{u}(s)\,ds
                    - \int_{t-\Delta t}^{t}\mathbf{D}(s)\mathbf{u}(s)\,ds
 - (\Delta t)^2\,\mathbf{D}'(t)\mathbf{u}(t)
                    + \mathcal{O}(\Delta t^4).
\label{eq:damping_combined}
\end{equation}

Next, we apply the ''midpoint-rule identity'' (valid for any $C^2$ function $H$),
\begin{align}
\int_{t}^{t+\Delta t} H(s)\,ds - \int_{t-\Delta t}^{t} H(s)\,ds
= \frac{\Delta t}{2}\bigl[ H(t+\Delta t) - h(t-\Delta t) \bigr]
  + \mathcal{O}(\Delta t^4),
\label{eq:midpoint_rule}
\end{align}
to $H(s)=\mathbf{D}(s)\mathbf{u}(s)$, which yields
\begin{align}
&\int_{t}^{t+\Delta t}\mathbf{D}(s)\mathbf{u}(s)\,ds
- \int_{t-\Delta t}^{t}\mathbf{D}(s)\mathbf{u}(s)\,ds \nonumber \\
&\quad = \frac{\Delta t}{2}
   \bigl[ \mathbf{D}(t+\Delta t)\mathbf{u}(t+\Delta t)
        - \mathbf{D}(t-\Delta t)\mathbf{u}(t-\Delta t) \bigr]
   + \mathcal{O}(\Delta t^4).
\label{eq:midpoint_applied}
\end{align}
%
%

By Taylor expansion, we also easily obtain
\begin{align}
\frac{\Delta t}{2}\bigl[ H(t+\Delta t)-H(t-\Delta t) \bigr]
= \Delta t^2 H'(t) + \mathcal{O}(\Delta t^4).
\label{eq:H_half_difference}
\end{align}
which together with 
$H'(t) = \mathbf{D}'(t)\mathbf{u}(t) + \mathbf{D}(t)\mathbf{u}'(t)$ yields
\begin{align}
&\frac{\Delta t}{2}\bigl[ \mathbf{D}(t+\Delta t)\mathbf{u}(t+\Delta t)
- \mathbf{D}(t-\Delta t)\mathbf{u}(t-\Delta t) \bigr] \nonumber \\
&\quad = \Delta t^2\bigl[ \mathbf{D}'(t)\mathbf{u}(t) + \mathbf{D}(t)\mathbf{u}'(t) \bigr] + \mathcal{O}(\Delta t^4).
\label{eq:expanded_difference}
\end{align}

By inserting \eqref{eq:expanded_difference} first into \eqref{eq:midpoint_applied} and then into \eqref{eq:damping_combined}, we thus obtain
\begin{align}
I_{\mathrm{D}} &= \Delta t^2\bigl[ \mathbf{D}'(t)\mathbf{u}(t) + \mathbf{D}(t)\mathbf{u}'(t) \bigr]
- (\Delta t)^2\mathbf{D}'(t)\mathbf{u}(t) + \mathcal{O}(\Delta t^4) \nonumber \\
&= \Delta t^2\mathbf{D}(t)\mathbf{u}'(t) + \mathcal{O}(\Delta t^4).
\label{eq:damping_final}
\end{align}

Finally, we approximate $\mathbf{u}'(t)$ using centered finite differences as
\begin{align}
\mathbf{u}'(t) = \frac{\mathbf{u}(t+\Delta t) - \mathbf{u}(t-\Delta t)}{2\Delta t}  + \mathcal{O}(\Delta t^2),
\label{eq:central_difference}
\end{align}
and substitute the resulting expression into \eqref{eq:damping_final} to obtain
\begin{align}
I_{\mathrm{D}} = \frac{\Delta t}{2}\mathbf{D}(t)\bigl[\mathbf{u}(t+\Delta t)-\mathbf{u}(t-\Delta t)\bigr] + \mathcal{O}(\Delta t^4).
\label{eq:damping_central}
\end{align}

Replacing $I_{\mathrm{D}}$ in \eqref{eq:substituted_integral} using \eqref{eq:damping_central}  yields
\begin{align}
\mathbf{u}(t+\Delta t)-2\mathbf{u}(t)+\mathbf{u}(t-\Delta t)
&= -\Delta t^2\int_{-1}^{1}(1-|\theta|)\,\mathbf{A}(t+\theta\Delta t)\mathbf{u}(t+\theta\Delta t)\,d\theta \nonumber \\
&\quad - \frac{\Delta t}{2}\mathbf{D}(t)\bigl[\mathbf{u}(t+\Delta t)-\mathbf{u}(t-\Delta t)\bigr] + \mathcal{O}(\Delta t^4),
\label{eq:final_before_rearrange}
\end{align}
and thus concludes the proof of the lemma.
\end{proof}

\end{appendix}

\bibliographystyle{plainnat}
\bibliography{references}

@incollection{dupont1973l2,
  author    = {Dupont, Todd},
  title     = {{$L^2$}-estimates for {G}alerkin methods for second order hyperbolic equations},
  booktitle = {Mathematical Aspects of Finite Elements in Partial Differential Equations},
  editor    = {de Boor, Carl},
  publisher = {Academic Press},
  year      = {1973},
  pages     = {239--265},
  }

@inproceedings{baker1976,
  author    = {Baker, Garth A.},
  title     = {Variational Methods for Hyperbolic Problems},
  booktitle = {Mathematical Aspects of Finite Elements in Partial Differential Equations},
  editor    = {de Boor, Carl},
  publisher = {Academic Press},
  year      = {1976},
  pages     = {215-233},
  address   = {New York}
  }

@article{aljarroudi_grote,
  author  = {Al~Jarroudi, Oussama and Grote, Marcus J.},
  title   = {Finite element convergence analysis for wave equations with
             time-dependent coefficients},
  journal = {arXiv preprint arXiv:2602.07990},
  year    = {2026},
  note    = {Submitted},
  url     = {https://arxiv.org/abs/2602.07990}
}

@article{bales1986higher,
  author = {Bales, Laurence A.},
  title = {Higher Order Single Step Fully Discrete Approximations for Second Order Hyperbolic Equations with Time Dependent Coefficients},
  journal = {SIAM J. Numer. Analysis},
  volume = {23},
  number = {1},
  pages = {27--43},
  year = {1986},
  doi = {10.1137/0723003}
}

@article{bales1984,
  author = {Bales, Laurence A.},
  title = {Semidiscrete and Single Step Fully Discrete Approximations for Second Order Hyperbolic Equations With Time-Dependent Coefficients},
  journal = {Math. Comp.},
  volume = {43},
  number = {168},
  pages = {383--414},
  year = {1984}
}

@article{baker1976error,
  author  = {Baker, Garth A.},
  title   = {Error estimates for finite element methods for second order hyperbolic equations},
  journal = {SIAM J. Numer. Analysis},
  year    = {1976},
  volume  = {13},
  number  = {4},
  pages   = {564--576},
  }

@article{ammari_cao_hiltunen2022,
  author  = {Ammari, Habib and Cao, Jinghao and Hiltunen, Erik Orvehed},
  title   = {Nonreciprocal wave propagation in space-time modulated media},
  journal = {Multiscale Model. Simul.},
  volume  = {20},
  number  = {4},
  pages   = {1228--1250},
  year    = {2022},
  doi     = {10.1137/21M1449427}
}

@article{ammari_cao_zeng2023,
  author  = {Ammari, Habib and Cao, Jinghao and Zeng, Xinmeng},
  title   = {Transmission properties of space-time modulated metamaterials},
  journal = {Stud. Appl. Math.},
  volume  = {150},
  pages   = {558--581},
  year    = {2023},
  doi     = {10.1111/sapm.12549}
}

@article{ammari_cao_hiltunen_rueff2023,
  author  = {Ammari, Habib and Cao, Jinghao and Hiltunen, Erik Orvehed
             and Rueff, Liora},
  title   = {Transmission properties of time-dependent one-dimensional
             metamaterials},
  journal = {J. Math. Phys.},
  volume  = {64},
  pages   = {121502},
  year    = {2023},
  doi     = {10.1063/5.0143778}
}

@article{DiazGrote09,
  author  = {Diaz, Julien and Grote, Marcus J.},
  title   = {Energy conserving explicit local time stepping for second-order
             wave equations},
  journal = {SIAM J. Sci. Comput.},
  volume  = {31},
  number  = {3},
  pages   = {1985--2014},
  year    = {2009},
  doi     = {10.1137/070709414}
}

@article{GroteMitkova2010,
  author  = {Grote, Marcus J. and Mitkova, Teodora},
  title   = {Explicit local time-stepping methods for {M}axwell's equations},
  journal = {J. Comput. Appl. Math.},
  volume  = {234},
  pages   = {3283--3302},
  year    = {2010},
  doi     = {10.1016/j.cam.2010.04.028}
}

@incollection{GroteMitkova2013,
  author    = {Grote, Marcus J. and Mitkova, Teodora},
  title     = {Explicit local time-stepping methods for time-dependent wave
               propagation},
  booktitle = {Direct and Inverse Problems in Wave Propagation and Applications},
  editor    = {Graham, Ivan and Langer, Ulrich and Melenk, Jens and Sini, Mourad},
  series    = {Radon Ser. Comput. Appl. Math.},
  volume    = {14},
  pages     = {187--218},
  publisher = {De Gruyter},
  address   = {Berlin},
  year      = {2013},
  doi       = {10.1515/9783110282283.187}
}

@article{GroteMitkova2013b,
  author  = {Grote, Marcus J. and Mitkova, Teodora},
  title   = {High-order explicit local time-stepping methods for damped wave
             equations},
  journal = {J. Comput. Appl. Math.},
  volume  = {239},
  pages   = {270--289},
  year    = {2013},
  doi     = {10.1016/j.cam.2012.09.046}
}

@article{GroteMe2015,
  author  = {Grote, Marcus J. and Mehlin, Michaela and Mitkova, Teodora},
  title   = {Runge--{K}utta-based explicit local time-stepping methods for
             wave propagation},
  journal = {SIAM J. Sci. Comput.},
  volume  = {37},
  number  = {2},
  pages   = {A747--A775},
  year    = {2015},
  doi     = {10.1137/140958293}
}

@article{GroteMichelSauter2021,
  author  = {Grote, Marcus J. and Michel, Simon and Sauter, Stefan A.},
  title   = {Stabilized leapfrog based local time-stepping method for the
             wave equation},
  journal = {Math. Comp.},
  volume  = {90},
  pages   = {2603--2643},
  year    = {2021},
  doi     = {10.1090/mcom/3650}
}

\end{document}